\documentclass[11pt,a4paper]{article}

\usepackage[a4paper,margin=1in]{geometry}
\usepackage{amsmath,amssymb,amsthm}
\usepackage{mathtools}
\usepackage{enumitem}
\usepackage{tikz}
\usepackage[hidelinks]{hyperref}

\newtheorem{theorem}{Theorem}[section]
\newtheorem{lemma}[theorem]{Lemma}
\newtheorem{proposition}[theorem]{Proposition}
\newtheorem{corollary}[theorem]{Corollary}
\newtheorem{conjecture}[theorem]{Conjecture}
\theoremstyle{definition}
\newtheorem{definition}[theorem]{Definition}
\newtheorem{remark}[theorem]{Remark}

\newcommand{\PP}{\mathbb{P}}
\newcommand{\Z}{\mathbb{Z}}
\newcommand{\Ztwo}{\mathbb{Z}_2}
\newcommand{\cN}{\mathcal{N}}
\newcommand{\cZ}{\mathcal{Z}}
\newcommand{\cB}{\mathcal{B}}
\newcommand{\cA}{\mathcal{A}}
\newcommand{\Lat}{\operatorname{Lat}}
\newcommand{\Lin}{\operatorname{Lin}}
\newcommand{\fw}{\operatorname{fw}}
\newcommand{\core}{G^{\circ}}

\title{Spanning non-bipartite quadrangulations of triangulations\\ of the projective plane}
\author{%
Taichi Endo\thanks{Department of Information Sciences,
Graduate School of Science and Technology,
Tokyo University of Science,
Noda, Japan.
E-mail: \texttt{taichi.endo.math@gmail.com}}
\and
Kenta Noguchi\thanks{Department of Information Science and Technology,
Tokyo University of Science,
Noda, Japan.
E-mail: \texttt{noguchi@rs.tus.ac.jp}}
\and
Yoshio Sano\thanks{Department of Computer Science,
Institute of Systems and Information Engineering,
University of Tsukuba,
Tsukuba, Ibaraki, Japan.
E-mail: \texttt{sano@cs.tsukuba.ac.jp}}
}
\date{}

\begin{document}
\maketitle

\begin{abstract}
A spanning quadrangulation of a triangulation $G$ of a closed surface is a spanning subgraph of $G$ that is a quadrangulation of the same surface.
Such subgraphs correspond to the perfect matchings of the dual cubic graph of $G$.
In 2024, Noguchi characterized the triangulations of the projective plane without spanning bipartite quadrangulations, and he expected that a triangulation of the projective plane has no spanning non-bipartite quadrangulation if and only if it is obtained from a $3$-colorable triangulation by pasting plane quasi-Eulerian triangulations into faces.
In this paper, we prove this characterization.
Together with Noguchi's theorem, this classifies the triangulations of the projective plane according to whether their spanning quadrangulations are all bipartite, all non-bipartite, or of both kinds.
Our main tool is the dimension of the space spanned by the differences of perfect matchings of the dual graph, modulo the space spanned by the edge cuts of $G$.
Using Lov\'asz's theorem on the matching lattice, we determine this dimension for all triangulations of closed surfaces without separating $3$-cycles.
As further consequences, every triangulation of an orientable closed surface other than the sphere has a spanning non-bipartite quadrangulation, and the same holds for every triangulation of face-width at least $4$ of a non-orientable closed surface of genus at least $2$.
The bound $4$ is best possible.
\end{abstract}



\section{Introduction and Main Results}\label{sec:intro}

All graphs are finite and simple unless otherwise specified.
A \emph{closed surface} is a compact connected $2$-manifold without boundary.
We write $\PP$ for the projective plane, $S^2$ for the sphere, and $\chi(S)$ for the Euler characteristic of a closed surface $S$.
A \emph{triangulation} of $S$ is a simple graph $G$ with at least four vertices embedded in $S$ such that every face is an open disk bounded by a $3$-cycle.
A triangulation of $S^2$ is called a \emph{plane triangulation}.
A \emph{quadrangulation} is defined in the same way with $4$-cycles.
A \emph{spanning quadrangulation} of $G$ is a spanning subgraph of $G$ which, with the induced embedding, is a quadrangulation of $S$.
If $M\subseteq E(G)$ contains exactly one edge of every face, then $G-M$ is a spanning quadrangulation, and every spanning quadrangulation arises in this way (Proposition~\ref{prop:quad}).
Identifying the edges of $G$ with the edges of its dual cubic graph $G^*$, such sets $M$ are exactly the perfect matchings of $G^*$.
Hence every triangulation has spanning quadrangulations, by Petersen's theorem~\cite{Petersen1891}.

Every quadrangulation of the sphere is bipartite, but on other closed surfaces a quadrangulation may be bipartite or not.
Following K\"undgen and Thomassen~\cite[Definition~2]{KundgenThomassen2017}, we call a triangulation \emph{q-even} if all its spanning quadrangulations are bipartite, \emph{q-odd} if all of them are non-bipartite, and \emph{q-mixed} if it has spanning quadrangulations of both kinds.
A triangulation is \emph{Eulerian} if all its vertices have even degree.
K\"undgen and Thomassen~\cite[Theorem~11]{KundgenThomassen2017} showed that an Eulerian triangulation of $\PP$ is q-mixed if its dual is bipartite, and q-even otherwise.
An Eulerian triangulation of $\PP$ has a non-bipartite dual if and only if it is $3$-colorable (Lemma~\ref{lem:eulerian}), and hence the q-even ones are the $3$-colorable ones (see also~\cite[Theorem~3]{Noguchi2024}).
Noguchi~\cite{Noguchi2024} determined the q-odd triangulations of $\PP$, that is, the triangulations of $\PP$ without spanning bipartite quadrangulations.
The pasting operation and the quasi-Eulerian triangulations are recalled in Sections~\ref{sec:triangulations} and~\ref{sec:pasting}.

\begin{theorem}[{Noguchi~\cite[Theorem~6]{Noguchi2024}}]\label{thm:noguchi}
A triangulation $G$ of $\PP$ has no spanning bipartite quadrangulation if and only if $G$ is obtained from $K_6$ embedded in $\PP$ by pasting, into some (possibly none) distinct faces of $K_6$, plane triangulations that are quasi-Eulerian with respect to the face along which they are pasted.
\end{theorem}

In the concluding remarks of~\cite{Noguchi2024}, Noguchi expected an analogous characterization of the triangulations of $\PP$ that have no spanning non-bipartite quadrangulation, which would extend the result of K\"undgen and Thomassen from Eulerian triangulations to all triangulations.
We state his expectation as a conjecture.

\begin{conjecture}[{Noguchi~\cite[Section~4]{Noguchi2024}}]\label{conj:noguchi}
A triangulation $G$ of $\PP$ has no spanning non-bipartite quadrangulation if and only if $G$ is obtained from a $3$-colorable triangulation of $\PP$ by pasting, into some (possibly none) distinct faces of it, plane triangulations that are quasi-Eulerian with respect to the face along which they are pasted.
\end{conjecture}

We prove Conjecture~\ref{conj:noguchi} in Theorem~\ref{thm:main} below.
A $3$-cycle $C$ of a triangulation $G$ of a closed surface $S$ is \emph{separating} if $S\setminus C$ is disconnected and each component of $S\setminus C$ contains a vertex of $G$.
See Definition~\ref{def:sep} and Remark~\ref{rem:sep} for an equivalent combinatorial formulation.
In $\PP$, the separating $3$-cycles are exactly the contractible $3$-cycles that do not bound a face (Lemma~\ref{lem:pp-sep}).
If a plane triangulation is pasted into a face $f$, then the boundary of $f$ becomes a separating $3$-cycle, and separating $3$-cycles are preserved by further pasting (Lemma~\ref{lem:sep-paste}).
Hence a triangulation of $\PP$ without separating $3$-cycles is obtained as in Conjecture~\ref{conj:noguchi} if and only if it is $3$-colorable.
For such triangulations we prove the following theorem, which is the heart of the matter.
Here and below, we say that a triangulation \emph{is $K_6$} if its graph is isomorphic to $K_6$.

\begin{theorem}\label{thm:core}
Let $G$ be a triangulation of $\PP$ without separating $3$-cycles.
\begin{enumerate}[label=\textup{(\alph*)}]
\item If $G$ is $K_6$, then $G$ is q-odd.
\item If $G$ is $3$-colorable, then $G$ is q-even.
\item Otherwise, $G$ is q-mixed.
\end{enumerate}
In particular, $G$ has no spanning non-bipartite quadrangulation if and only if $G$ is $3$-colorable.
\end{theorem}

For a general triangulation $G$ of $\PP$, we use the following structure.
Every separating $3$-cycle $C$ bounds a closed disk $D(C)$, and the disks of two separating $3$-cycles are nested or have disjoint interiors (Lemma~\ref{lem:nested}).
The \emph{core} $\core$ of $G$ is obtained by deleting all vertices inside the disks of the maximal separating $3$-cycles $S_1,\dots,S_k$.
It is a triangulation of $\PP$ without separating $3$-cycles in which $S_1,\dots,S_k$ are faces, and $G$ is obtained from $\core$ by pasting the plane triangulations $H_i$ formed by $D(S_i)$ and the face $S_i$ into the faces $S_i$ (Section~\ref{sec:cores}).
We say that $H_i$ \emph{admits a full face at $S_i$} if $H_i$ has a $2$-coloring of its vertices in which $S_i$ is the only monochromatic face.

\begin{theorem}\label{thm:main}
For a triangulation $G$ of $\PP$ the following are equivalent.
\begin{enumerate}[label=\textup{(\roman*)}]
\item $G$ has no spanning non-bipartite quadrangulation.
\item $G$ is obtained from a $3$-colorable triangulation of $\PP$ by pasting, into some (possibly none) distinct faces of it, plane triangulations that are quasi-Eulerian with respect to the face along which they are pasted.
\item The core $\core$ is $3$-colorable, and each $H_i$ is quasi-Eulerian with respect to $S_i$.
\item The core $\core$ is $3$-colorable, and no $H_i$ admits a full face at $S_i$.
\end{enumerate}
In particular, Conjecture~\ref{conj:noguchi} is true.
\end{theorem}

If $G$ has no separating $3$-cycles, then $\core=G$ and $k=0$, and the equivalence of (i) and (iv) is the last statement of Theorem~\ref{thm:core}.
Our proofs of the equivalence of (i) and (iv) and of the implication from (ii) to (i) do not use the results of~\cite{Noguchi2024}.
Only the implication from (iv) to (iii) uses Noguchi's characterization of quasi-Eulerian triangulations (Lemma~\ref{lem:qe}).
The main external tool is Lov\'asz's theorem on the matching lattice~\cite{Lovasz1987}.
We use it only to determine the space spanned by the differences of perfect matchings (Lemma~\ref{lem:A}), and it enters the proof of Theorem~\ref{thm:main} only through Theorem~\ref{thm:core}~(c).
Together with Theorem~\ref{thm:noguchi}, Theorem~\ref{thm:main} gives the following classification.

\begin{corollary}\label{cor:classification}
Let $G$ be a triangulation of $\PP$.
Then exactly one of the following holds.
\begin{enumerate}[label=\textup{(\alph*)}]
\item $G$ is q-even.
This holds if and only if $G$ is obtained as in Theorem~\ref{thm:main}~\textup{(ii)}.
\item $G$ is q-odd.
This holds if and only if $G$ is obtained as in Theorem~\ref{thm:noguchi}.
\item $G$ is q-mixed.
\end{enumerate}
\end{corollary}

Our proof of Theorem~\ref{thm:core} is based on a general result on triangulations of closed surfaces.
Let $G$ be a triangulation of a closed surface $S$, and let $D=G^*$.
We identify $E(D)$ with $E(G)$ and regard subsets of $E(G)$ as vectors over $\Ztwo$, where the sum of two sets is their symmetric difference.
Let $\cZ(D)$ be the cycle space of $D$, which consists of the sets of edges that meet every face of $G$ in an even number of edges.
Let $\cB(D)$ be the subspace spanned by the sets $\delta_G(v)$ of edges of $G$ at the vertices $v$ of $G$, which consists of the edge cuts of $G$.
Let $\cA(D)$ be the subspace spanned by the sets $M+N$, where $M$ and $N$ are perfect matchings of $D$.
Then $\cA(D)$ and $\cB(D)$ are subspaces of $\cZ(D)$, and $\dim\cZ(D)-\dim\cB(D)=2-\chi(S)$ (Lemma~\ref{lem:dim}).
Let
\[
d(G)=\dim\bigl(\cA(D)+\cB(D)\bigr)-\dim\cB(D).
\]
A spanning quadrangulation $G-M$ is bipartite if and only if the $2$-factor $E(G)\setminus M$ of $D$ lies in $\cB(D)$ (Lemma~\ref{lem:bip}).
Since $(E(G)\setminus M)+(E(G)\setminus N)=M+N$, the number $d(G)$ is the dimension of the affine subspace of $\cZ(D)/\cB(D)$ spanned by the cosets of the sets $E(G)\setminus M$.
In particular, $G$ has a spanning non-bipartite quadrangulation if $d(G)>0$ (Proposition~\ref{prop:affine}~(a)).
Moreover, if $S=\PP$, then $d(G)\le1$, with equality if and only if $G$ is q-mixed (Proposition~\ref{prop:affine}~(b)).

\begin{theorem}\label{thm:rank}
Let $G$ be a triangulation of a closed surface $S$.
\begin{enumerate}[label=\textup{(\roman*)}]
\item If $G^*$ is bipartite, then $d(G)=2-\chi(S)$.
\item Suppose that $G^*$ is not bipartite and that $G$ has no separating $3$-cycle.
If $G$ is $K_6$, then $S=\PP$ and $d(G)=0$.
Otherwise, $d(G)=1-\chi(S)$ if $G$ is Eulerian, and $d(G)=2-\chi(S)$ if $G$ has a vertex of odd degree.
\end{enumerate}
\end{theorem}

If $G^*$ is bipartite, then $G$ is Eulerian, since the faces at a vertex $v$ form a cycle of length $\deg(v)$ in $G^*$.
Hence, for a triangulation $G$ without separating $3$-cycles other than $K_6$, Theorem~\ref{thm:rank} states that $d(G)=1-\chi(S)$ if $G$ is Eulerian and $G^*$ is not bipartite, and $d(G)=2-\chi(S)$ otherwise.
For $S=S^2$, the dual of an Eulerian triangulation is bipartite (Lemma~\ref{lem:parity-plane}), and thus the case $d(G)=1-\chi(S)$ does not occur.
The assumption on separating $3$-cycles in (ii) cannot be omitted (Remark~\ref{rem:rank-sharp}).
Proposition~\ref{prop:plane-rank} determines how the rank changes when plane triangulations are pasted into distinct faces of a triangulation without separating $3$-cycles.

For a triangulation $G\ne K_6$ of $\PP$ without separating $3$-cycles, Theorem~\ref{thm:rank} gives $d(G)=0$ if and only if $G$ is Eulerian and $G^*$ is not bipartite, that is, if and only if $G$ is $3$-colorable.
This is the main step in the proof of Theorem~\ref{thm:core}.
If $\chi(S)\le0$ and $G$ has no separating $3$-cycle, then $d(G)\ge1$.
Since a triangulation can be decomposed along its separating $3$-cycles into triangulations of simpler closed surfaces (Lemma~\ref{lem:decomp}), we obtain the following consequences for other closed surfaces.
K\"undgen and Thomassen conjectured that every triangulation of sufficiently large face-width of an orientable closed surface other than the sphere has a spanning non-bipartite quadrangulation~\cite[Conjecture~20]{KundgenThomassen2017}, and they proved that every Eulerian triangulation of the torus has one~\cite[Corollary~17]{KundgenThomassen2017}.
Nakamoto, Noguchi, and Ozeki proved the conjecture for Eulerian triangulations~\cite{NakamotoNoguchiOzeki2019} (see~\cite[Remark~18]{KundgenThomassen2017}), and K\"undgen and Thomassen believed that it holds for all Eulerian triangulations of orientable closed surfaces without any condition on the width~\cite[Section~7]{KundgenThomassen2017}.
The condition on the face-width is not needed, even for triangulations that are not Eulerian.

\begin{corollary}\label{cor:orientable}
A triangulation of an orientable closed surface $S$ has a spanning non-bipartite quadrangulation if and only if $S$ is not the sphere.
\end{corollary}

In fact, for every triangulation $G$ of an orientable closed surface of genus $g$, we have $d(G)\ge g$, and the spanning quadrangulations of $G$ realize at least $g$ distinct nonzero cosets of $\cB(G^*)$ in $\cZ(G^*)$ (Proposition~\ref{prop:genus}).

The \emph{face-width} $\fw(G)$ of a triangulation $G$ of a closed surface $S$ is the minimum number of points in which a non-contractible closed curve in $S$ meets $G$.
For triangulations it equals the length of a shortest non-contractible cycle~\cite{Mohar1997}.
In particular, $\fw(G)\ge3$.
K\"undgen and Thomassen constructed q-even triangulations of $\PP$ of arbitrarily large face-width~\cite[Corollary~12~(iii)]{KundgenThomassen2017}.
Let $N_k$ denote the non-orientable closed surface of genus $k$.
Thus $N_1=\PP$ and $\chi(N_k)=2-k$.
For $k\ge2$, Nakamoto, Noguchi, and Ozeki outlined a proof that every Eulerian triangulation of $N_k$ of sufficiently large face-width has a spanning non-bipartite quadrangulation~\cite[Remark~3]{NakamotoNoguchiOzeki2019}.
We show that face-width $4$ suffices, even for triangulations that are not Eulerian.

\begin{corollary}\label{cor:nonorientable}
Let $k\ge2$, and let $G$ be a triangulation of $N_k$.
If every separating $3$-cycle of $G$ is contractible, in particular if $\fw(G)\ge4$, then $G$ has a spanning non-bipartite quadrangulation.
Moreover, for every $k\ge2$, there is a q-even triangulation of $N_k$ of face-width $3$.
\end{corollary}

Our approach is based on the subspace $\cB(D)$.
For a triangulation of $\PP$, it has codimension $1$ in $\cZ(D)$, and the coset of the $2$-factor $E(G)\setminus M$ is the type of the spanning quadrangulation $G-M$ (Definition~\ref{def:type}).
By Lov\'asz's theorem, $\cA(D)=\cZ(D)$ if $D$ is bipartite, and $\cA(D)$ consists of the even subgraphs of $D$ of even size if $D$ is a brick other than the Petersen graph (Lemma~\ref{lem:A}).
The dual of a triangulation without separating $3$-cycles is a brick if it is not bipartite (Lemma~\ref{lem:bicritical}), and the Petersen graph is the dual of $K_6$.
These facts give Theorem~\ref{thm:rank}.
To prove Theorem~\ref{thm:core}, we also use the double cover of $\PP$ by the sphere (Lemma~\ref{lem:eulerian}) and a parity lemma for $3$-colorable triangulations of $\PP$ (Lemma~\ref{lem:parity}).
The parity lemma concerns \emph{$\{1,3\}$-factors} of $D$, that is, spanning subgraphs with all degrees in $\{1,3\}$.
Triangulations with separating $3$-cycles are decomposed along them (Lemma~\ref{lem:decomp}).
For $\PP$, a transfer lemma (Lemma~\ref{lem:transfer}) reduces Theorem~\ref{thm:main} to Theorem~\ref{thm:core} and to $\{1,3\}$-factors with exactly one vertex of degree $3$ (Lemma~\ref{lem:fullface}).
The quasi-Eulerian triangulations are exactly the plane triangulations that do not admit such factors at the pasted face (Lemma~\ref{lem:qe}).

The paper is organized as follows.
Section~\ref{sec:prelim} contains preliminaries on triangulations and separating $3$-cycles, spanning quadrangulations and their types, matching theory, pasting, parity lemmas, and quasi-Eulerian triangulations.
In Section~\ref{sec:rank}, we study the space spanned by the differences of perfect matchings, prove Theorem~\ref{thm:rank}, and give a lower bound for $d(G)$ in terms of the genus.
Section~\ref{sec:coreproof} contains the proof of Theorem~\ref{thm:core}, and Section~\ref{sec:mainproof} contains the proofs of Theorem~\ref{thm:main} and Corollary~\ref{cor:classification}.
We also show in Section~\ref{sec:one-pasting} that if several pastings of plane triangulations turn a q-even or q-odd triangulation of $\PP$ into a q-mixed one, then one of these pastings suffices, and we determine in Section~\ref{sec:plane-rank} how such pastings change $d(G)$.
In Section~\ref{sec:surfaces}, we prove Corollaries~\ref{cor:orientable} and~\ref{cor:nonorientable}.

\section{Preliminaries}\label{sec:prelim}

We refer to~\cite{MoharThomassen2001} for graphs on surfaces and to~\cite{LovaszPlummer1986} for matching theory.

\subsection{Triangulations and Separating 3-Cycles}\label{sec:triangulations}

\begin{definition}\label{def:tri}
Let $S$ be a closed surface.
A \emph{triangulation} of $S$ is a simple graph $G$ with at least four vertices embedded in $S$ such that every face is an open disk bounded by a $3$-cycle.
We write $F(G)$ for the set of faces and $\partial f$ for the set of the three edges of a face $f$.
The \emph{dual} $G^*$ has vertex set $F(G)$, and we identify its edges with the edges of $G$: the edge $e$ of $G$ joins, in $G^*$, the two faces that contain $e$.
For $K\subseteq F(G)$, let $\partial K$ be the set of edges that lie on exactly one face of $K$.
\end{definition}

Let $G$ be a triangulation of a closed surface $S$.
Every edge lies on two faces, which are distinct.
Two distinct faces have distinct vertex sets: two faces with the same three vertices would contain the same three edges and hence would be the only faces at these edges, and their closures would form a sphere with three vertices that is open and closed in $S$.
Consequently two distinct faces share at most one edge, the faces around a vertex $v$ form a wheel whose rim is a cycle of length $\deg(v)\ge3$, and $G^*$ is a connected simple cubic graph.
Euler's formula gives $|E(G)|=3(|V(G)|-\chi(S))$ and $|F(G)|=2(|V(G)|-\chi(S))$.
In particular, $|F(G)|$ is even and at least $4$.

A set $Z\subseteq E(G)$ is an \emph{even subgraph} if every vertex is incident with an even number of edges of $Z$.
For edge sets, and for sets of faces, we write $Z_1+Z_2$ for the symmetric difference.
For $K\subseteq F(G)$, the set $\partial K$ is an even subgraph: the faces around a vertex $v$ form a cyclic sequence, and the edges of $\partial K$ at $v$ are the places where this sequence passes between $K$ and $F(G)\setminus K$.
Moreover, $\partial(K_1+K_2)=\partial K_1+\partial K_2$.

\begin{definition}\label{def:sep}
A $3$-cycle $C$ of a triangulation $G$ is \emph{separating} if $E(C)=\partial K$ for some $K\subseteq F(G)$ with $|K|\ge2$ and $|F(G)\setminus K|\ge2$.
\end{definition}

A $3$-edge-cut $\delta(U)$ of a cubic graph $H$ is \emph{trivial} if $|U|=1$ or $|V(H)\setminus U|=1$, and $H$ is \emph{cyclically $4$-edge-connected} if it is $3$-edge-connected and all its $3$-edge-cuts are trivial.
Here $\delta(U)$, or $\delta_H(U)$, denotes the set of edges with exactly one end in $U$.

\begin{lemma}\label{lem:cuts}
Let $G$ be a triangulation of a closed surface, and let $D=G^*$.
\begin{enumerate}[label=\textup{(\alph*)}]
\item For $\emptyset\ne K\subsetneq F(G)$, the edge cut $\delta_D(K)$ is the set $\partial K$, which is a non-empty even subgraph of $G$.
Consequently, $D$ is $3$-edge-connected, and every $3$-edge-cut of $D$ is the edge set of a $3$-cycle of $G$.
\item If $K,K'\subseteq F(G)$ satisfy $\partial K=\partial K'$, then $K'=K$ or $K'=F(G)\setminus K$.
In particular, the boundary of a face is not a separating $3$-cycle.
\item The graph $D$ is cyclically $4$-edge-connected if and only if $G$ has no separating $3$-cycle.
\item If $C$ is a separating $3$-cycle with $E(C)=\partial K$, then $K$ and $F(G)\setminus K$ induce connected subgraphs of $D$.
\end{enumerate}
\end{lemma}

\begin{proof}
(a) An edge lies in $\delta_D(K)$ if and only if exactly one of its faces is in $K$.
Hence $\delta_D(K)=\partial K$, which is an even subgraph.
It is non-empty, since $D$ is connected.
As $G$ is simple, a non-empty even subgraph has at least three edges, and if it has exactly three, it is a $3$-cycle.

(b) We have $\partial(K+K')=\partial K+\partial K'=\emptyset$, and hence $K+K'\in\{\emptyset,F(G)\}$ by (a).
If a $3$-cycle $C$ bounds a face $f$, then $E(C)=\partial\{f\}$, and thus the only sets with boundary $E(C)$ are $\{f\}$ and $F(G)\setminus\{f\}$.

(c) By (a), the non-trivial $3$-edge-cuts of $D$ are the sets $\partial K$ with $|K|\ge2$ and $|F(G)\setminus K|\ge2$ that are edge sets of $3$-cycles, that is, the edge sets of the separating $3$-cycles.

(d) Since $\delta_D(K)=E(C)$, every component $Q$ of $D-E(C)$ lies in $K$ or in $F(G)\setminus K$, and $\delta_D(V(Q))\subseteq E(C)$.
By (a), $|\delta_D(V(Q))|\ge3$.
Hence $\delta_D(V(Q))=E(C)$, and every edge of $C$ has exactly one end in $V(Q)$.
As an edge has only two ends, $D-E(C)$ has at most two components, and therefore its components are $K$ and $F(G)\setminus K$.
\end{proof}

\begin{definition}\label{def:pasting}
Let $G_1$ and $G_2$ be triangulations of closed surfaces $S_1$ and $S_2$, and let $f_1\in F(G_1)$ and $f_2\in F(G_2)$.
Removing the open faces $f_1$ and $f_2$ and identifying their boundary triangles by a homeomorphism that maps vertices to vertices gives a graph $G$ embedded in the connected sum $S_1\# S_2$.
Following~\cite[Section~2.1]{Noguchi2024}, we say that $G$ is obtained from $G_1$ and $G_2$ by \emph{pasting} $f_1$ and $f_2$.
If $G_2$ is a plane triangulation, we also say that $G$ is obtained by pasting $G_2$ into the face $f_1$ of $G_1$ (with respect to $f_2$).
Pasting several triangulations into distinct faces is defined in the same way.
\end{definition}

The graph $G$ is a triangulation of $S_1\# S_2$: it is simple, since the only edges of $G_i$ between vertices of $f_i$ are the edges of $\partial f_i$, and its faces are the faces of $G_1$ and $G_2$ other than $f_1$ and $f_2$.
We denote by $\Delta$ the $3$-cycle of $G$ formed by the identified boundaries, and we regard $E(G_1)$ and $E(G_2)$ as subsets of $E(G)$.
Thus $E(G_1)\cap E(G_2)=E(\Delta)$.
Counting vertices, edges, and faces gives $\chi(S_1\# S_2)=\chi(S_1)+\chi(S_2)-2$.

\begin{lemma}\label{lem:sep-paste}
Let $G$ be obtained from triangulations $G_1$ and $G_2$ by pasting $f_1$ and $f_2$.
Then $\Delta$ is a separating $3$-cycle of $G$, and every separating $3$-cycle of $G_1$ is a separating $3$-cycle of $G$.
\end{lemma}

\begin{proof}
For $i=1,2$ let $F_i=F(G_i)\setminus\{f_i\}$.
Then $|F_i|\ge3$ and $E(\Delta)=\partial F_1$, and hence $\Delta$ is separating.
Let $C$ be a separating $3$-cycle of $G_1$, with $E(C)=\partial_{G_1}L$, where $|L|\ge2$ and $|F(G_1)\setminus L|\ge2$.
Let $\hat L=(L\setminus\{f_1\})\cup F_2$ if $f_1\in L$, and $\hat L=L$ otherwise.
An edge of $E(G_1)\setminus E(\Delta)$ lies on the same two faces in $G$ and in $G_1$.
An edge of $\Delta$ lies on $f_1$ and a face $g\in F_1$ in $G_1$, and on $g$ and a face of $F_2$ in $G$.
An edge of $E(G_2)\setminus E(\Delta)$ lies on two faces of $F_2$.
Hence $\partial_G\hat L=\partial_{G_1}L=E(C)$.
Moreover, $|\hat L|\ge|L|$ and $|F(G)\setminus\hat L|\ge|F(G_1)\setminus L|$, and thus $C$ is a separating $3$-cycle of $G$.
\end{proof}

Conversely, every separating $3$-cycle arises from pasting.

\begin{lemma}\label{lem:decomp}
Let $G$ be a triangulation of a closed surface $S$, and let $C$ be a separating $3$-cycle of $G$ with $E(C)=\partial K$.
For $L\in\{K,F(G)\setminus K\}$, let $G_L$ be the graph formed by the vertices and edges of $G$ that lie on faces in $L$, embedded with the faces in $L$ and one additional face $c_L$ bounded by $C$.
Then $G_L$ is a triangulation of a closed surface $S_L$ with fewer vertices than $G$, and $G$ is obtained from $G_K$ and $G_{F(G)\setminus K}$ by pasting $c_K$ and $c_{F(G)\setminus K}$.
Consequently, $\chi(S)=\chi(S_K)+\chi(S_{F(G)\setminus K})-2$, and if $S$ is orientable, then $S_K$ and $S_{F(G)\setminus K}$ are orientable as well.
\end{lemma}

\begin{proof}
Let $L\in\{K,F(G)\setminus K\}$, and let $L'$ be the other set.
An edge not in $C$ is not in $\partial L$, and thus its two faces are both in $L$ or both in $L'$.
Hence the cyclic sequence of faces around a vertex not on $C$ never passes between $L$ and $L'$, and around a vertex $u$ of $C$ it passes between $L$ and $L'$ exactly at the two edges of $C$ at $u$.
Thus the faces of $L$ at $u$ form an interval of this cyclic sequence, which is closed up by $c_L$.
Consequently, every point of the space $S_L$ formed by the closed faces in $L$ and the closed disk $c_L$ has a neighborhood homeomorphic to an open disk, and $S_L$ is connected by Lemma~\ref{lem:cuts}~(d).
Therefore, $S_L$ is a closed surface, and $G_L$ is a simple graph embedded in $S_L$ whose faces are open disks bounded by $3$-cycles.
If all vertices of the faces in $L$ were on $C$, then these faces would be bounded by $C$, as $G$ is simple, and since $|L|\ge2$, two distinct faces would have the same vertex set.
Hence some face in $L$ has a vertex $w$ not on $C$.
It follows that $|V(G_L)|\ge4$ and that all faces at $w$ are in $L$.
The same argument for $L'$ gives a vertex of $G$ that is not in $G_L$.
Thus $G_L$ is a triangulation of $S_L$ with fewer vertices than $G$.
By construction, $G$ is obtained from $G_K$ and $G_{F(G)\setminus K}$ by pasting $c_K$ and $c_{F(G)\setminus K}$, which gives the formula for $\chi(S)$.

Finally, suppose that $S$ is orientable, and orient the faces of $G$ in such a way that the two faces at every edge traverse it in opposite directions.
The sum of the oriented boundaries of the faces in $L$ is an integral $1$-cycle with coefficients $\pm1$ on the edges of $C$ and $0$ elsewhere, and hence it traverses $C$ in one direction.
Orienting $c_L$ in the opposite direction, we obtain orientations of the faces of $G_L$ that are opposite on every edge, and therefore $S_L$ is orientable.
\end{proof}

\begin{remark}\label{rem:sep}
Let $C$ be a $3$-cycle of a triangulation $G$ of a closed surface $S$.
Suppose first that $E(C)=\partial K$ with $\emptyset\ne K\ne F(G)$.
Then the open faces in $K$, together with the open edges and the vertices not in $C$ all of whose faces are in $K$, form an open set $U_K$, and $S\setminus C$ is the disjoint union of $U_K$ and $U_{F(G)\setminus K}$.
By the proof of Lemma~\ref{lem:decomp}, $U_K$ contains a vertex if and only if $|K|\ge2$.
Conversely, suppose that $S\setminus C$ is disconnected, and let $K$ be the set of faces in one component.
Then $\emptyset\ne K\subsetneq F(G)$ and $\partial K\subseteq E(C)$, and thus equality follows from Lemma~\ref{lem:cuts}~(a).
As in the proof of Lemma~\ref{lem:cuts}~(d), the faces on each side induce a connected subgraph of $G^*$, and therefore $U_K$ and $U_{F(G)\setminus K}$ are the two components.
Hence $C$ is separating in the sense of Definition~\ref{def:sep} if and only if $S\setminus C$ is disconnected and each component of $S\setminus C$ contains a vertex of $G$.
Separating $3$-cycles need not be contractible.
For instance, the $3$-cycle $\Delta$ in Definition~\ref{def:pasting} is not contractible if neither $S_1$ nor $S_2$ is the sphere, since a contractible simple closed curve bounds a disk~\cite{Epstein1966}.
\end{remark}

\begin{lemma}\label{lem:pp-sep}
Let $G$ be a triangulation of $\PP$, and let $C$ be a separating $3$-cycle of $G$ with $E(C)=\partial K$.
Then exactly one of $G_K$ and $G_{F(G)\setminus K}$ is a plane triangulation, and the other one is a triangulation of $\PP$.
Let $K(C)$ be the member $L$ of $\{K,F(G)\setminus K\}$ for which $G_L$ is a plane triangulation, and let $D(C)$ be the union of the closed faces in $K(C)$.
Then $D(C)$ is the only closed disk in $\PP$ bounded by $C$.
In particular, $C$ is contractible.
Conversely, every contractible $3$-cycle of $G$ that does not bound a face is separating.
\end{lemma}

\begin{proof}
By Lemma~\ref{lem:decomp}, $\chi(S_K)+\chi(S_{F(G)\setminus K})=3$ and both are at most $2$.
Hence one of $S_K$ and $S_{F(G)\setminus K}$ is a sphere and the other one has Euler characteristic $1$, that is, it is $\PP$.
The set $D(C)$ is obtained from a sphere by removing an open disk bounded by a $3$-cycle, and thus it is a closed disk bounded by $C$ by the Jordan--Schoenflies theorem.
Two distinct closed disks bounded by $C$ would have disjoint interiors, and their union would be a sphere that is open and closed in $\PP$.
Hence $D(C)$ is unique.

Conversely, let $C$ be a contractible $3$-cycle that does not bound a face.
Then $C$ bounds a closed disk $\Omega$~\cite{Epstein1966}.
The interior of $\Omega$ contains a vertex of $G$, since otherwise the faces in $\Omega$ would triangulate a disk with three vertices, which is a single face.
Also $\PP\setminus\Omega$ contains a vertex of $G$: otherwise every face outside $\Omega$ would be bounded by $C$, there would thus be only one such face, and $\PP$ would be a sphere.
Hence $C$ is separating by Remark~\ref{rem:sep}.
\end{proof}

Thus the separating $3$-cycles of a triangulation of $\PP$ are its contractible $3$-cycles that do not bound a face, in accordance with~\cite[Section~2.1]{Noguchi2024}.

\subsection{Spanning Quadrangulations and Their Types}\label{sec:types}

\begin{proposition}[{\cite{KundgenThomassen2017,NakamotoNoguchiOzeki2019,Noguchi2024}}]\label{prop:quad}
A spanning subgraph $Q$ of a triangulation $G$ of a closed surface $S$ is a spanning quadrangulation if and only if $Q=G-M$ for a perfect matching $M$ of $G^*$.
\end{proposition}

\begin{proof}
If $M$ is a perfect matching of $G^*$, then every face of $G-M$ is the union of the two faces of $G$ that contain an edge $e\in M$, and it is bounded by a $4$-cycle, since the vertices of the two faces that are not on $e$ are distinct.
Conversely, let $Q$ be a spanning quadrangulation.
Every face of $Q$ is a disk bounded by a $4$-cycle, and it is triangulated by the faces of $G$ that it contains, without interior vertices since $Q$ is spanning.
Hence it consists of two faces of $G$ that share one edge of $E(G)\setminus E(Q)$.
Thus every face of $G$ contains exactly one edge of $M=E(G)\setminus E(Q)$.
\end{proof}

\begin{definition}\label{def:spaces}
Let $G$ be a triangulation of a closed surface, and let $D=G^*$.
We regard subsets of $E(G)=E(D)$ as vectors of $\Ztwo^{E(G)}$.
The \emph{cycle space} $\cZ(D)$ consists of the sets $Z\subseteq E(G)$ with $|Z\cap\partial f|$ even for every face $f$.
Let $\cB(D)$ be the subspace spanned by the sets $\delta_G(v)$ with $v\in V(G)$.
Thus $\cB(D)=\{\delta_G(U):U\subseteq V(G)\}$, since $\delta_G(U)=\sum_{v\in U}\delta_G(v)$.
Let $\cA(D)$ be the subspace spanned by the sets $M+N$, where $M$ and $N$ are perfect matchings of $D$, and let $d(G)=\dim(\cA(D)+\cB(D))-\dim\cB(D)$.
A \emph{$\{1,3\}$-factor} of $D$ is a set $X\subseteq E(G)$ with $|X\cap\partial f|\in\{1,3\}$ for every face $f$.
In $D$, it is a spanning subgraph in which every vertex has degree $1$ or $3$.
Its \emph{full faces} are the faces $f$ with $\partial f\subseteq X$, and $Y(X)$ denotes the set of full faces.
The perfect matchings of $D$ are the $\{1,3\}$-factors without full faces.
For a $\{1,3\}$-factor $X$ let $C_X=E(G)\setminus X$.
\end{definition}

\begin{lemma}\label{lem:dim}
Let $G$ be a triangulation of a closed surface $S$, and let $D=G^*$.
\begin{enumerate}[label=\textup{(\alph*)}]
\item $\cB(D)\subseteq\cZ(D)$ and $\cA(D)\subseteq\cZ(D)$, and $C_X\in\cZ(D)$ for every $\{1,3\}$-factor $X$ of $D$.
\item $\dim\cB(D)=|V(G)|-1$ and $\dim\cZ(D)-\dim\cB(D)=2-\chi(S)$.
In particular, $\cZ(D)=\cB(D)$ if $S=S^2$, and $\cB(D)$ has codimension $1$ in $\cZ(D)$ if $S=\PP$.
\end{enumerate}
\end{lemma}

\begin{proof}
(a) A face contains $0$ or $2$ edges of $\delta_G(U)$, and $0$ or $2$ edges of $C_X$.
If $M$ and $N$ are perfect matchings of $D$, then every vertex of $D$ is incident with $0$ or $2$ edges of $M+N$.

(b) The linear map $U\mapsto\delta_G(U)$ from $\Ztwo^{V(G)}$ onto $\cB(D)$ has kernel $\{\emptyset,V(G)\}$, since $G$ is connected.
Hence $\dim\cB(D)=|V(G)|-1$.
As $D$ is connected, $\dim\cZ(D)=|E(D)|-|V(D)|+1=|E(G)|-|F(G)|+1$.
Now Euler's formula gives the second statement.
\end{proof}

The spaces $\cZ(D)$ and $\cB(D)$ are the spaces of $1$-cocycles and $1$-coboundaries of the cell complex given by $G$ with coefficients in $\Ztwo$, and hence $\cZ(D)/\cB(D)\cong H^1(S;\Ztwo)$.
We shall not use this fact.

\begin{lemma}\label{lem:colorings}
Let $G$ be a triangulation of a closed surface.
For $\varphi\colon V(G)\to\Ztwo$ let $X_\varphi$ be the set of monochromatic edges.
Then $X_\varphi$ is a $\{1,3\}$-factor of $G^*$ whose full faces are the monochromatic faces of $\varphi$, and $C_{X_\varphi}=\delta_G(\varphi^{-1}(1))\in\cB(G^*)$.
Conversely, if $X$ is a $\{1,3\}$-factor of $G^*$ with $C_X\in\cB(G^*)$, then $X=X_\varphi$ for some $\varphi$.
In particular, if $G$ is a plane triangulation, then every $\{1,3\}$-factor of $G^*$ is of the form $X_\varphi$.
\end{lemma}

\begin{proof}
A face has either one or three monochromatic edges, and three exactly when it is monochromatic.
The edges that are not monochromatic are the edges of $\delta_G(\varphi^{-1}(1))$.
Conversely, if $C_X=\delta_G(U)$, then $X=X_\varphi$ for the characteristic function $\varphi$ of $U$.
The last statement follows from Lemma~\ref{lem:dim}.
\end{proof}

\begin{lemma}\label{lem:bip}
Let $G$ be a triangulation of a closed surface, and let $M$ be a perfect matching of $G^*$.
Then $G-M$ is bipartite if and only if $C_M\in\cB(G^*)$.
In particular, every plane triangulation is q-even.
\end{lemma}

\begin{proof}
If $\varphi\colon V(G)\to\Ztwo$ is a proper $2$-coloring of $G-M$ and $uw\in M$ lies on the face $uvw$, then $uv,vw\notin M$, and thus $\varphi(u)=\varphi(w)$.
Hence $M=X_\varphi$, and $C_M\in\cB(G^*)$ by Lemma~\ref{lem:colorings}.
Conversely, if $C_M=\delta_G(U)$, then the edges of $G-M$ are the edges of $\delta_G(U)$, and therefore $U$ and $V(G)\setminus U$ are the color classes of a proper $2$-coloring of $G-M$.
The last statement follows from Lemma~\ref{lem:dim}~(b).
\end{proof}

\begin{definition}\label{def:type}
Let $G$ be a triangulation of $\PP$.
By Lemma~\ref{lem:dim}~(b), $\cZ(G^*)/\cB(G^*)$ has order $2$.
The \emph{type} of a $\{1,3\}$-factor $X$ of $G^*$ is the element $\kappa(X)$ of $\Ztwo$ such that $\kappa(X)=0$ if and only if $C_X\in\cB(G^*)$.
For a perfect matching $M$ of $G^*$, $\kappa(M)$ is also called the type of the spanning quadrangulation $G-M$.
\end{definition}

Since $C_X+C_{X'}=X+X'$, two $\{1,3\}$-factors $X$ and $X'$ have the same type if and only if $X+X'\in\cB(G^*)$.
By Lemmas~\ref{lem:colorings} and~\ref{lem:bip}, a $\{1,3\}$-factor $X$ is of the form $X_\varphi$ if and only if $\kappa(X)=0$, and $G-M$ is bipartite if and only if $\kappa(M)=0$.

\begin{remark}
Let $C$ be a non-contractible cycle of a triangulation $G$ of $\PP$.
Since a cycle meets every edge cut of $G$ in an even number of edges, $|E(C)\setminus X|=|E(C)\cap C_X|$ is even if $\kappa(X)=0$.
By~\cite[Theorem~15]{Noguchi2024} (see also~\cite{NakamotoNoguchiOzeki2019}), $G-M$ is bipartite if and only if $|E(C)\setminus M|$ is even.
Hence $\kappa(M)\equiv|E(C)\setminus M|\pmod2$ for every perfect matching $M$ of $G^*$.
\end{remark}

\subsection{Matching Theory and Duals of Triangulations}\label{sec:duals}

\begin{definition}\label{def:brick}
A connected graph $H$ is \emph{matching covered} if it has at least two vertices and every edge lies in a perfect matching.
It is \emph{bicritical} if $H-u-v$ has a perfect matching for all distinct vertices $u,v$.
A \emph{brick} is a $3$-connected bicritical graph.
For a matching covered graph $H$, let $\Lat(H)\subseteq\Z^{E(H)}$ be the lattice generated by the incidence vectors of the perfect matchings, and let $\Lin(H)\subseteq\mathbb{R}^{E(H)}$ be the linear space spanned by them.
For $x\in\mathbb{R}^{E(H)}$ and $A\subseteq E(H)$ write $x(A)=\sum_{e\in A}x_e$, and let $\delta(v)$ denote the set of edges at a vertex $v$.
\end{definition}

Bricks are matching covered and non-bipartite.

\begin{theorem}[Lov\'asz~\cite{Lovasz1987} and Edmonds, Lov\'asz, and Pulleyblank~\cite{EdmondsLovaszPulleyblank1982}]\label{thm:lovasz}
Let $H$ be a bipartite matching covered graph, or a brick other than the Petersen graph.
Then
\[
\Lat(H)=\{x\in\Z^{E(H)}: x(\delta(u))=x(\delta(v))\text{ for all }u,v\in V(H)\}.
\]
\end{theorem}

Indeed, Lov\'asz proved that $\Lat(H)=\Lin(H)\cap\Z^{E(H)}$ for every matching covered graph $H$ that has no Petersen brick in its tight cut decomposition~\cite{Lovasz1987} (see also~\cite{CarvalhoLucchesiMurty2002}).
Bipartite matching covered graphs have no bricks at all in this decomposition.
By~\cite{EdmondsLovaszPulleyblank1982}, the perfect matching polytope of $H$ has dimension $|E(H)|-|V(H)|+1$ if $H$ is bipartite and $|E(H)|-|V(H)|$ if $H$ is a brick.
This is also the dimension of the affine space $\{x: x(\delta(v))=1\text{ for all }v\}$, since the incidence matrix of the connected graph $H$ has rank $|V(H)|-1$ if $H$ is bipartite and $|V(H)|$ otherwise.
Hence this space is the affine hull of the polytope, and $\Lin(H)=\{x: x(\delta(u))=x(\delta(v))\text{ for all }u,v\}$.

We also use Tutte's theorem~\cite{Tutte1947} and the theorem of B\"abler~\cite{Babler1938} that every edge of a $2$-edge-connected cubic graph lies in a perfect matching (see also~\cite{LovaszPlummer1986} and~\cite[Theorem~17]{Noguchi2024}), which strengthens Petersen's theorem~\cite{Petersen1891}.
By Lemma~\ref{lem:cuts}~(a), the dual of every triangulation is matching covered.

The following lemma is~\cite[Theorem~23]{Noguchi2024}, where it is noted that the statement is~\cite[Exercise~16.4.10]{BondyMurty2008} and its proof is left to the reader.
We include a proof for completeness.

\begin{lemma}\label{lem:bicritical}
Let $H$ be a cyclically $4$-edge-connected cubic graph that is not bipartite.
Then $H$ is bicritical, and hence a brick.
\end{lemma}

\begin{proof}
Suppose that $H-u-v$ has no perfect matching for some distinct $u,v$.
By Tutte's theorem there is a set $A\subseteq V(H)\setminus\{u,v\}$ such that $H-B$ has $q>|A|$ odd components, where $B=A\cup\{u,v\}$.
As $|V(H)|$ is even, both $|V(H)\setminus B|$ and $q$ have the parity of $|A|$, and hence $q\ge |A|+2=|B|$.
For an odd component $L$ of $H-B$ we have $|\delta(L)|=3|L|-2|E(H[L])|$, which is odd, and thus $|\delta(L)|\ge 3$.
If $|\delta(L)|=3$, then $|L|=1$, since $|V(H)\setminus L|\ge|B|\ge 2$ and all $3$-edge-cuts of $H$ are trivial.
Counting the edges between $B$ and the odd components gives
\[
3|B|\le 3q\le\sum_{L}|\delta(L)|\le 3|B|-2|E(H[B])|.
\]
Hence equality holds throughout: $B$ is independent, every odd component is a single vertex sending three edges to $B$, and there are no further edges.
Consequently, there are no even components, and $H$ is bipartite with parts $B$ and $V(H)\setminus B$, a contradiction.
Finally, a cubic graph that is $3$-edge-connected is $3$-connected.
\end{proof}

\begin{lemma}\label{lem:nonor}
If $G$ is a $3$-colorable triangulation of $\PP$, then $G$ is Eulerian and $G^*$ is not bipartite.
\end{lemma}

\begin{proof}
Let $c$ be a proper $3$-coloring with colors in $\Z_3$.
The neighbors of a vertex $v$ form a cycle that is colored alternately with the two colors other than $c(v)$, and hence $\deg(v)$ is even.
Orient every face $f$ in such a way that the colors of its vertices increase by $1$ along the orientation.
If two faces $uvw$ and $uvw'$ share the edge $uv$, then $c(w)=c(w')$, and thus both orientations traverse $uv$ in the same direction.
If $G^*$ had a proper $2$-coloring, reversing the orientations of the faces of one color would give orientations of all faces that are opposite on every common edge, that is, an orientation of $\PP$.
\end{proof}

\subsection{Pasting and Bipartiteness}\label{sec:paste}

\begin{lemma}\label{lem:paste}
Let $G$ be obtained from triangulations $G_1$ and $G_2$ by pasting $f_1$ and $f_2$.
\begin{enumerate}[label=\textup{(\alph*)}]
\item If $X$ is a $\{1,3\}$-factor of $G^*$, then $X_i=X\cap E(G_i)$ is a $\{1,3\}$-factor of $G_i^*$ for $i=1,2$.
The face $f_i$ is a full face of $X_i$ if and only if $|X\cap E(\Delta)|=3$, and the other full faces of $X_i$ are the full faces of $X$ that are faces of $G_i$.
\item In \textup{(a)}, $C_X\in\cB(G^*)$ if and only if $C_{X_1}\in\cB(G_1^*)$ and $C_{X_2}\in\cB(G_2^*)$.
\item If $X_i$ is a $\{1,3\}$-factor of $G_i^*$ for $i=1,2$ and $X_1\cap E(\Delta)=X_2\cap E(\Delta)$, then $X_1\cup X_2$ is a $\{1,3\}$-factor of $G^*$.
\item For every perfect matching $M_1$ of $G_1^*$, there is a perfect matching $M$ of $G^*$ with $M\cap E(G_1)=M_1$, and $G_1-M_1$ is a subgraph of $G-M$.
In particular, if $G_1$ has a spanning non-bipartite quadrangulation, then $G$ has one as well.
\end{enumerate}
\end{lemma}

\begin{proof}
(a) A face $g\ne f_i$ of $G_i$ is a face of $G$ with $\partial g\subseteq E(G_i)$, and hence $|X_i\cap\partial g|=|X\cap\partial g|\in\{1,3\}$.
Let $\{i,j\}=\{1,2\}$.
The number $|F(G_j)|-1$ of faces of $G_j$ other than $f_j$ is odd, and thus the sum of the odd numbers $|X\cap\partial g|$ over these faces is odd.
An edge of $X$ in $E(G_j)\setminus E(\Delta)$ lies on two of these faces, and an edge of $X\cap E(\Delta)$ lies on exactly one of them.
Hence $|X\cap E(\Delta)|$ is odd, and $|X_i\cap\partial f_i|=|X\cap E(\Delta)|\in\{1,3\}$.
The statements on full faces are now clear.

(b) By Lemma~\ref{lem:colorings}, we have to show that $X=X_\varphi$ for some $\varphi\colon V(G)\to\Ztwo$ if and only if $X_i=X_{\varphi_i}$ for some $\varphi_i\colon V(G_i)\to\Ztwo$, for $i=1,2$.
If $X=X_\varphi$, we take for $\varphi_i$ the restriction of $\varphi$ to $V(G_i)$.
Conversely, the colorings $\varphi_1$ and $\varphi_2$ have the same monochromatic edges on the triangle $\Delta$, and a $2$-coloring of a triangle is determined by its monochromatic edges up to exchanging the two colors.
Replacing $\varphi_2$ by $1+\varphi_2$ if necessary, we may assume that $\varphi_1$ and $\varphi_2$ agree on $V(\Delta)=V(G_1)\cap V(G_2)$, and their union $\varphi$ satisfies $X_\varphi=X_1\cup X_2=X$.

(c) Every face $g$ of $G$ is a face of some $G_i$ with $g\ne f_i$, and $(X_1\cup X_2)\cap\partial g=X_i\cap\partial g$, since $X_j\cap E(G_i)=X_j\cap E(\Delta)\subseteq X_i$ for $j\ne i$.

(d) The set $M_1\cap E(\Delta)=M_1\cap\partial f_1$ consists of one edge $e$.
Since $G_2^*$ is a $2$-edge-connected cubic graph (Lemma~\ref{lem:cuts}), it has a perfect matching $M_2$ containing $e$ by B\"abler's theorem.
By (c), $M=M_1\cup M_2$ is a $\{1,3\}$-factor of $G^*$, and it has no full faces, since its full faces would be full faces of $M_1$ or $M_2$.
Moreover, $M\cap E(G_1)=M_1$, and hence $E(G_1)\setminus M_1\subseteq E(G)\setminus M$.
\end{proof}

Since pasting several triangulations into distinct faces can be carried out one at a time, Lemma~\ref{lem:paste} can be applied repeatedly in this situation.

\subsection{Parity Lemmas}\label{sec:parity}

For a finite set $E$, let $\ell\colon\Ztwo^{E}\to\Ztwo$ be the linear map with $\ell(Z)\equiv|Z|\pmod2$.
The following lemma contains the result of K\"undgen and Thomassen that $3$-colorable triangulations of $\PP$ are q-even.

\begin{lemma}\label{lem:parity}
Let $G$ be a $3$-colorable triangulation of $\PP$, and let $X$ be a $\{1,3\}$-factor of $G^*$.
Then $\kappa(X)\equiv|Y(X)|\pmod 2$.
Consequently, the following hold.
\begin{enumerate}[label=\textup{(\roman*)}]
\item $G$ is q-even~\textup{\cite[Theorem~11]{KundgenThomassen2017}}.
\item Every $2$-coloring of $V(G)$ has an even number of monochromatic faces.
In particular, $G$ has no $2$-coloring with exactly one monochromatic face.
\end{enumerate}
\end{lemma}

\begin{proof}
Let $D=G^*$.
By Lemma~\ref{lem:nonor}, $G$ is Eulerian and $D$ is not bipartite.
Since every set $\delta_G(v)$ has even size, $\cB(D)\subseteq\cZ(D)\cap\ker\ell$.
An odd cycle of $D$ lies in $\cZ(D)$ but not in $\ker\ell$.
Therefore, $\cZ(D)\cap\ker\ell$ has codimension $1$ in $\cZ(D)$, and the same holds for $\cB(D)$ by Lemma~\ref{lem:dim}~(b).
Hence $\cB(D)=\cZ(D)\cap\ker\ell$.
Every edge lies on two faces.
Thus
\[
2|X|=\sum_{f\in F(G)}|X\cap\partial f|=|F(G)|+2|Y(X)|,
\]
and $|C_X|=|E(G)|-|X|=\tfrac32|F(G)|-\tfrac12|F(G)|-|Y(X)|=|F(G)|-|Y(X)|$.
As $|F(G)|$ is even and $C_X\in\cZ(D)$, we obtain that $\kappa(X)=0$ if and only if $|Y(X)|$ is even.

Statement (i) is the case $Y(X)=\emptyset$, together with Lemma~\ref{lem:bip}.
For (ii), the monochromatic edges of a $2$-coloring form a $\{1,3\}$-factor of type $0$ whose full faces are the monochromatic faces (Lemma~\ref{lem:colorings}).
\end{proof}

Statement (ii) also follows from~\cite[Lemma~14]{NakamotoNoguchiOzeki2019} (see also~\cite[Lemma~18]{Noguchi2024}), which states that every $2$-coloring of an Eulerian triangulation of a closed surface has an even number of monochromatic faces.
On the sphere we have the following integral statement.
Its last part is~\cite[Lemma~22~(i)]{Noguchi2024}, and we give the same counting argument.

\begin{lemma}\label{lem:parity-plane}
Let $W$ be an Eulerian plane triangulation.
Then $W^*$ is bipartite.
If the faces of $W$ are properly colored red and blue and $X$ is a $\{1,3\}$-factor of $W^*$, then $Y(X)$ contains equally many red and blue faces.
In particular, every $2$-coloring of $V(W)$ has equally many red and blue monochromatic faces.
\end{lemma}

\begin{proof}
Every cycle of $W^*$ lies in $\cZ(W^*)=\cB(W^*)$ (Lemma~\ref{lem:dim}~(b)), and thus it is a sum of sets $\delta_W(v)$, which have even size since $W$ is Eulerian.
Hence every cycle of $W^*$ is even, and $W^*$ is bipartite.
Let $R$ and $B$ be the sets of red and blue faces.
Every edge of $W$ lies on one red and one blue face.
Therefore, $3|R|=|E(W)|=3|B|$, and counting the edges of $X$ at the red faces and at the blue faces gives
\[
|R|+2|Y(X)\cap R|=|X|=|B|+2|Y(X)\cap B|.
\]
Hence $|Y(X)\cap R|=|Y(X)\cap B|$.
The last statement follows from Lemma~\ref{lem:colorings}.
\end{proof}

Since $W^*$ is connected, the proper $2$-coloring of the faces of $W$ is unique up to exchanging the colors.

\subsection{Quasi-Eulerian Triangulations}\label{sec:pasting}

Noguchi defined plane quasi-Eulerian triangulations recursively~\cite[Section~2.1]{Noguchi2024}.
By the Jordan curve theorem, a $3$-cycle of a plane triangulation is separating if and only if it does not bound a face.

\begin{definition}\label{def:qe}
A plane triangulation $T$ is \emph{quasi-Eulerian with respect to a face $f$} if it is obtained as follows from an Eulerian plane triangulation $W$ without separating $3$-cycles that has $f$ as a face.
Properly color the faces of $W$ red and blue such that $f$ is red.
Then paste arbitrary plane triangulations into some of the red faces other than $f$, and paste triangulations that are quasi-Eulerian, with respect to the pasted face, into some of the blue faces.
(The recursion starts with the triangulations in which nothing is pasted into blue faces.)
\end{definition}

For example, the octahedron is quasi-Eulerian with respect to every face, and $K_4$ is quasi-Eulerian with respect to no face.

\begin{definition}\label{def:fullface}
A plane triangulation $T$ \emph{admits a full face at} a face $f$ if $T$ has a $2$-coloring of its vertices in which $f$ is the only monochromatic face.
\end{definition}

\begin{lemma}\label{lem:qe-easy}
Let $T$ be a plane triangulation that is quasi-Eulerian with respect to a face $f$.
Then $T$ does not admit a full face at $f$.
\end{lemma}

\begin{proof}
We use induction on $|V(T)|$.
Let $T$ be obtained as in Definition~\ref{def:qe} from an Eulerian plane triangulation $W$ without separating $3$-cycles whose faces are colored red and blue with $f$ red, and let $T_g$ denote the triangulation pasted into a face $g$ of $W$.
Suppose that $\varphi$ is a $2$-coloring of $T$ in which $f$ is the only monochromatic face, and consider its restriction to $V(W)$.
A face of $W$ into which nothing is pasted is a face of $T$, and hence it is not monochromatic unless it is $f$.
If $T_g$ is pasted into $g$ and $g$ is monochromatic, then the restriction of $\varphi$ to $V(T_g)$ is a $2$-coloring of $T_g$ in which $g$ is the only monochromatic face, since the other faces of $T_g$ are faces of $T$ other than $f$.
If $g$ is blue, then $T_g$ is quasi-Eulerian with respect to $g$ and has fewer vertices than $T$, and therefore this is impossible by induction.
Hence all monochromatic faces of the restriction are red, and $f$ is one of them.
This contradicts Lemma~\ref{lem:parity-plane}.
\end{proof}

\begin{lemma}\label{lem:qe}
Let $T$ be a plane triangulation and $f$ a face of $T$.
Then $T$ is quasi-Eulerian with respect to $f$ if and only if $T$ does not admit a full face at $f$.
\end{lemma}

\begin{proof}
A $2$-coloring of $T$ in which $f$ is the only monochromatic face is the same as an extension of a monochromatic $2$-coloring of $f$ to a $2$-coloring of $T$ with exactly one monochromatic face.
By~\cite[Lemma~20~(i)]{Noguchi2024}, such an extension exists if and only if $T$ is not quasi-Eulerian with respect to $f$.
This is equivalent to the lemma.
The implication from left to right is also Lemma~\ref{lem:qe-easy}.
\end{proof}

\section{The Rank of Perfect Matching Differences}\label{sec:rank}

In this section we prove Theorem~\ref{thm:rank} and a lower bound for $d(G)$ in terms of the genus.

\subsection{\texorpdfstring{Matching Differences and the Proof of Theorem~\ref{thm:rank}}{Matching Differences and the Proof of Theorem 1.6}}\label{sec:rankproof}

For a graph $H$, let $\cZ(H)\subseteq\Ztwo^{E(H)}$ be the cycle space, which consists of the even subgraphs of $H$, and let $\cA(H)$ be the subspace spanned by the sets $M+N$, where $M$ and $N$ are perfect matchings of $H$.
For the dual $H=G^*$ of a triangulation $G$, these are the spaces of Definition~\ref{def:spaces}.
If $M$ and $N$ are perfect matchings, then $M+N$ is a disjoint union of cycles that alternate between edges of $M$ and edges of $N$, and conversely, for a cycle $C$ whose edges alternate between $M$ and $E(H)\setminus M$, the set $N=M+E(C)$ is a perfect matching with $M+N=E(C)$.
Hence $\cA(H)$ is the subspace spanned by the alternating cycles of $H$.

\begin{lemma}\label{lem:A}
Let $H$ be a matching covered graph.
\begin{enumerate}[label=\textup{(\alph*)}]
\item If $H$ is bipartite, then $\cA(H)=\cZ(H)$.
\item If $H$ is a brick other than the Petersen graph, then $\cA(H)=\cZ(H)\cap\ker\ell$.
\end{enumerate}
\end{lemma}

\begin{proof}
Every vertex is incident with $0$ or $2$ edges of $M+N$, and $|M+N|=|M|+|N|-2|M\cap N|$ is even, as all perfect matchings have $|V(H)|/2$ edges.
Hence $\cA(H)\subseteq\cZ(H)\cap\ker\ell$, and if $H$ is bipartite, then $\cZ(H)\subseteq\ker\ell$.
It remains to show that every $Z\in\cZ(H)$ with $|Z|$ even lies in $\cA(H)$.

Let $d_v=-\frac12|Z\cap\delta(v)|$ for $v\in V(H)$, which is an integer.
We first find $y\in\Z^{E(H)}$ with $y(\delta(v))=d_v$ for all $v$.
For a walk $v_0e_1v_1\dots e_kv_k$, giving the edges $e_1,e_2,\dots,e_k$ the coefficients $1,-1,1,\dots$, added up if an edge occurs several times, we obtain $y$ with $(y(\delta(v)))_v=\mathbf{e}_{v_0}+(-1)^{k-1}\mathbf{e}_{v_k}$.
If $H$ is bipartite with color classes $P$ and $Q$, then paths give $\mathbf{e}_u-\mathbf{e}_v$ for $u,v$ in the same class and $\mathbf{e}_u+\mathbf{e}_v$ for $u,v$ in different classes.
These vectors generate the group of all $c\in\Z^{V(H)}$ with $\sum_{v\in P}c_v=\sum_{v\in Q}c_v$, which contains $(d_v)_v$, since $\sum_{v\in P}|Z\cap\delta(v)|=|Z|=\sum_{v\in Q}|Z\cap\delta(v)|$.
If $H$ is a brick, then $H$ is connected and not bipartite, and hence walks of both parities give $\mathbf{e}_u\pm\mathbf{e}_v$ for all $u,v$.
These vectors generate the group of all $c\in\Z^{V(H)}$ with $\sum_vc_v$ even, which contains $(d_v)_v$, since $\sum_vd_v=-|Z|$ is even.

Now $x=\mathbf{1}_Z+2y$ satisfies $x(\delta(v))=0$ for all $v$, and thus $x\in\Lat(H)$ by Theorem~\ref{thm:lovasz}.
Write $x=\sum_i\lambda_i\mathbf{1}_{M_i}$ with $\lambda_i\in\Z$ and perfect matchings $M_i$.
Then $\sum_i\lambda_i=x(\delta(v))=0$, and hence $x=\sum_i\lambda_i(\mathbf{1}_{M_i}-\mathbf{1}_{M_0})$ for any perfect matching $M_0$.
Reducing modulo $2$, we obtain $Z=\sum_i\lambda_i(M_i+M_0)\in\cA(H)$.
\end{proof}

Part (a) of Lemma~\ref{lem:A} is also~\cite[Theorem~9]{KundgenThomassen2017}, which states that the alternating cycles of a bipartite graph in which every edge lies in a perfect matching generate its cycle space.
The above argument gives (a) and (b) at the same time.
K\"undgen and Thomassen~\cite[Section~4]{KundgenThomassen2017} also observed that the alternating cycles of a non-bipartite matching covered graph may span a subspace of $\cZ(H)\cap\ker\ell$ of much smaller dimension.
By (b), this does not happen for bricks other than the Petersen graph.

\begin{proposition}\label{prop:affine}
Let $G$ be a triangulation of a closed surface $S$, let $D=G^*$, and let $M_0$ be a perfect matching of $D$.
Then the affine subspace of $\cZ(D)/\cB(D)$ spanned by the cosets $C_M+\cB(D)$, where $M$ ranges over the perfect matchings of $D$, is $C_{M_0}+(\cA(D)+\cB(D))/\cB(D)$, and it has dimension $d(G)$.
Consequently, the following hold.
\begin{enumerate}[label=\textup{(\alph*)}]
\item If $d(G)>0$, then $G$ has a spanning non-bipartite quadrangulation.
\item If $S=\PP$, then $d(G)\le1$, and $d(G)=1$ if and only if $G$ is q-mixed.
\end{enumerate}
\end{proposition}

\begin{proof}
For perfect matchings $M$ and $N$ we have $C_M+C_N=M+N=(M+M_0)+(N+M_0)$.
Hence $\cA(D)$ is spanned by the sets $C_M+C_{M_0}$, and the affine subspace of $\cZ(D)$ spanned by the sets $C_M$ is $C_{M_0}+\cA(D)$.
Its image in $\cZ(D)/\cB(D)$ is the affine subspace spanned by the cosets $C_M+\cB(D)$, and it has dimension $\dim((\cA(D)+\cB(D))/\cB(D))=d(G)$.

(a) If $C_M\in\cB(D)$ for every $M$, then this affine subspace is a single point, and $d(G)=0$.
Hence if $d(G)>0$, then $C_M\notin\cB(D)$ for some $M$, and $G-M$ is not bipartite by Lemma~\ref{lem:bip}.

(b) If $S=\PP$, then $\cZ(D)/\cB(D)$ has order $2$ (Lemma~\ref{lem:dim}~(b)).
Hence $d(G)\le1$, and $d(G)=1$ if and only if the cosets $C_M+\cB(D)$ are not all equal, that is, if and only if the perfect matchings of $D$ do not all have the same type.
By Lemma~\ref{lem:bip}, this means that $G$ is q-mixed.
\end{proof}

\begin{lemma}\label{lem:k6}
\begin{enumerate}[label=\textup{(\alph*)}]
\item If $G$ is a triangulation of a closed surface $S$ and $G^*$ is the Petersen graph, then $S=\PP$ and $G$ is $K_6$.
\item The graph $K_6$ is a triangulation only of $\PP$.
As a triangulation of $\PP$, it is q-odd, and $d(K_6)=0$.
\end{enumerate}
\end{lemma}

\begin{proof}
(a) We have $|F(G)|=10$ and $|E(G)|=15$, and hence $|V(G)|=\chi(S)+5\le7$ by Euler's formula.
A simple graph with $15$ edges has at least $6$ vertices, and thus $\chi(S)\ge1$.
If $S$ were the sphere, then $G^*$ would be planar, but the Petersen graph is not.
Hence $S=\PP$ and $|V(G)|=6$, and therefore $G$ is $K_6$.

(b) If $K_6$ triangulates $S$, then it has $10$ faces, and hence $\chi(S)=6-15+10=1$ and $S=\PP$.
A perfect matching of the dual has $5$ edges, and thus every spanning quadrangulation of $K_6$ has $10$ edges, whereas a bipartite graph with $6$ vertices has at most $9$ edges.
Hence $K_6$ is q-odd (see also~\cite[Section~1]{KundgenThomassen2017}), and $d(K_6)=0$ by Proposition~\ref{prop:affine}~(b).
\end{proof}

\begin{proof}[Proof of Theorem~\ref{thm:rank}]
Let $D=G^*$.
(i) The graph $D$ is matching covered (Section~\ref{sec:duals}).
If $D$ is bipartite, then $\cA(D)=\cZ(D)$ by Lemma~\ref{lem:A}~(a), and $d(G)=\dim\cZ(D)-\dim\cB(D)=2-\chi(S)$ by Lemma~\ref{lem:dim}~(b).

(ii) If $G$ is $K_6$, then $S=\PP$ and $d(G)=0$ by Lemma~\ref{lem:k6}~(b).
Otherwise, $D$ is not the Petersen graph by Lemma~\ref{lem:k6}~(a).
By Lemma~\ref{lem:cuts}~(c), $D$ is cyclically $4$-edge-connected.
Hence it is a brick by Lemma~\ref{lem:bicritical}, and $\cA(D)=\cZ(D)\cap\ker\ell$ by Lemma~\ref{lem:A}~(b).
An odd cycle of $D$ lies in $\cZ(D)$ but not in $\ker\ell$, and thus $\dim\cA(D)=\dim\cZ(D)-1$.
If $G$ has a vertex $v$ of odd degree, then $\delta_G(v)\in\cB(D)\setminus\cA(D)$, and therefore $\cA(D)+\cB(D)=\cZ(D)$ and $d(G)=2-\chi(S)$.
If $G$ is Eulerian, then every set $\delta_G(v)$ has even size.
Hence $\cB(D)\subseteq\cZ(D)\cap\ker\ell=\cA(D)$, and
\[
d(G)=\dim\cA(D)-\dim\cB(D)=\dim\cZ(D)-1-\dim\cB(D)=1-\chi(S). \qedhere
\]
\end{proof}

\begin{remark}\label{rem:rank-sharp}
The assumption on separating $3$-cycles in Theorem~\ref{thm:rank}~(ii) cannot be omitted.
Let $G$ be obtained from $K_6$ embedded in $\PP$ by pasting the octahedron into a face.
The three vertices of this face have degree $5+4-2=7$ in $G$, and hence $G^*$ is not bipartite.
By Theorem~\ref{thm:noguchi}, $G$ is q-odd, and thus $d(G)=0$ by Proposition~\ref{prop:affine}~(b), whereas $2-\chi(\PP)=1$.
\end{remark}

\subsection{A Lower Bound in Terms of the Genus}\label{sec:genus}

To bound $d(G)$ from below, we retain contributions from both sides of a separating $3$-cycle by considering sums of matching differences that vanish on a prescribed face.

\begin{proposition}\label{prop:genus}
Let $G$ be a triangulation of an orientable closed surface of genus $g$.
Then $d(G)\ge g$.
As $M$ ranges over the perfect matchings of $G^*$, the cosets $C_M+\cB(G^*)$ take at least $g+1$ distinct values in $\cZ(G^*)/\cB(G^*)$, at least $g$ of them nonzero.

More precisely, decompose $G$ along separating $3$-cycles using Lemma~\ref{lem:decomp} until none remain.
If $t$ of the resulting triangulations have positive genus and non-bipartite duals, then $d(G)\ge 2g-t$.
\end{proposition}

\begin{proof}
For any closed surface, fix such a decomposition into triangulations $H_i$ of surfaces $S_i$.
Put $e_i=2-\chi(S_i)$.
We prove that
\[
 d(G)\ge\sum_i c_i,\qquad
 c_i=\begin{cases}
 e_i &\text{if }H_i^*\text{ is bipartite},\\
 \max\{0,e_i-1\}&\text{otherwise}.
 \end{cases}
\]

For a triangulation $T$ write $\cA_T=\cA(T^*)$, $\cB_T=\cB(T^*)$, and $\mathcal{H}(T)=\cZ(T^*)/\cB_T$.
For a face $f$ of $T$, let $\cA_T(f)$ consist of the vectors of $\cA_T$ vanishing on the three edges of $f$, and let $a(T,f)$ be the dimension of its image in $\mathcal{H}(T)$.
We have
\[
 d(T)\ge a(T,f)
 =\dim \cA_T(f)-\dim(\cA_T(f)\cap \cB_T)
 \ge \dim \cA_T-\dim \cB_T.
\]
Indeed, the restrictions of vectors in $\cZ(T^*)$ to $\partial f$ lie in the two-dimensional space of even-weight vectors.
The cuts at the three vertices of $f$ span this space upon restriction.
Hence $\dim \cA_T(f)\ge\dim \cA_T-2$ and $\dim(\cA_T(f)\cap \cB_T)\le\dim \cB_T-2$.

For every final piece we obtain $a(H_i,f)\ge c_i$.
If $H_i^*$ is bipartite, its matching differences span its cycle space by Lemma~\ref{lem:A}~(a).
Otherwise it is a brick by Lemmas~\ref{lem:cuts}~(c) and~\ref{lem:bicritical}.
Except for the Petersen graph, Lemma~\ref{lem:A}~(b) gives codimension at most one in the cycle space.
The bounds follow from Lemma~\ref{lem:dim}.
For the Petersen graph, Lemma~\ref{lem:k6} gives $e_i=1$, and hence $c_i=0$.

Suppose $T$ is obtained by pasting faces $s_1,s_2$ of $T_1,T_2$, respectively, and $f$ is a surviving face of $T_1$.
We claim that
\[
 a(T,f)\ge a(T_1,f)+a(T_2,s_2).
\]
Choose representatives in $\cA_{T_1}(f)$ of a basis of its image.
Write each as a sum of differences of perfect matchings.
Extend each matching using Lemma~\ref{lem:paste}~(d).
The resulting sums belong to $\cA_T(f)$ and restrict to the original representatives on $T_1$.

Next choose representatives in $\cA_{T_2}(s_2)$ in the same way.
For each of the three common edges $e$, fix a perfect matching $P_e$ of $T_1^*$ containing $e$.
Such matchings exist by B\"abler's theorem~\cite{Babler1938}, since $T_1^*$ is cubic and $3$-edge-connected by Lemma~\ref{lem:cuts}~(a).
Extend each matching on $T_2^*$ by taking its union with $P_e$, where $e$ is its unique edge on $s_2$, as in Lemma~\ref{lem:paste}~(c) and~(d).
Since each representative vanishes on $\partial s_2$, each $e\in\partial s_2$ occurs in an even number of matching terms, and hence the same $P_e$ is used an even number of times.
Thus the contributions on $T_1$ cancel identically, including on $f$, while the restriction to $T_2$ is the chosen representative.

If a linear combination of these sums is a cut of $T$, it restricts to a cut of $T_1$.
Independence modulo $\cB_{T_1}$ forces the first group of coefficients to vanish.
Restricting to $T_2$ then forces the others to vanish, proving the claim.

Every face of $T$ is a face of $T_1$ or of $T_2$.
Interchanging the roles of $T_1$ and $T_2$, we obtain the corresponding inequality for the surviving faces of $T_2$.
Hence we can apply induction to every face of $T$, and induction on the number of pastings gives $d(G)\ge a(G,f)\ge\sum_i c_i$ for every face $f$ of $G$.

In the orientable case, Lemma~\ref{lem:decomp} gives $\sum_i g_i=g$, where $g_i$ is the genus of $S_i$.
Thus $\sum_i c_i=2g-t$ and $t\le g$.
By Proposition~\ref{prop:affine} the classes $C_M+\cB(G^*)$ of the spanning quadrangulations span an affine space of dimension $d(G)$, and hence there are at least $d(G)+1$ of them.
At most one is zero, and the nonzero classes give non-bipartite spanning quadrangulations by Lemma~\ref{lem:bip}.
\end{proof}

\begin{remark}\label{rem:genus-sharp}
The bound $d(G)\ge g$ in Proposition~\ref{prop:genus} is best possible for every $g\ge1$.
Let $J$ be the triangulation of the torus obtained from the quadrangulation $C_3\mathbin{\square}C_3$ with nine faces by adding a vertex in each face and joining it to the four vertices of the face.
The degrees of $J$ are $4$ and $8$, and thus $J$ is Eulerian.
Every $3$-cycle of $J$ bounds a face or is one of the six $3$-cycles of $C_3\mathbin{\square}C_3$, which do not separate the torus.
Hence $J$ has no separating $3$-cycle.
In each of the three faces of a row of $C_3\mathbin{\square}C_3$, three consecutive faces of $J$ lead from one side to the opposite side.
Together they form a cycle of length $9$ in $J^*$, and thus $J^*$ is not bipartite.
By Theorem~\ref{thm:rank}~(ii), $d(J)=1$.

Let $W$ be an Eulerian plane triangulation with at least $g$ red faces in a proper coloring of its faces with the colors red and blue.
Let $G$ be obtained from $W$ and $g$ copies $J_1,\dots,J_g$ of $J$ by pasting $g$ distinct red faces of $W$ and faces of $J_1,\dots,J_g$.
Then $G$ is a triangulation of an orientable closed surface of genus $g$.
Let $M$ be a perfect matching of $G^*$.
By Lemma~\ref{lem:paste}~(a), $M\cap E(W)$ is a $\{1,3\}$-factor of $W^*$ all of whose full faces are red, and it has no full faces by Lemma~\ref{lem:parity-plane}.
Hence $M\cap E(J_j)$ is a perfect matching of $J_j^*$ for every $j$.
Consequently, restriction maps $\cA(G^*)$ into $\cA(J_j^*)$ for every $j$ and into $\cZ(W^*)=\cB(W^*)$.
If $Z\in\cA(G^*)$ restricts to a cut of every $J_j$, then $Z$ is a cut of $G$, since the vertex labelings defining the cuts of $W$ and of $J_j$ agree on the common triangle after possibly exchanging the two labels on $J_j$.
Thus restriction induces an injective linear map from $\cA(G^*)/(\cA(G^*)\cap\cB(G^*))$ into the direct sum of the spaces $\cA(J_j^*)/(\cA(J_j^*)\cap\cB(J_j^*))$.
Comparing dimensions, we obtain $d(G)\le\sum_{j=1}^{g}d(J_j)=g$.
\end{remark}

\section{\texorpdfstring{Proof of Theorem~\ref{thm:core}}{Proof of Theorem 1.3}}\label{sec:coreproof}

Besides Theorem~\ref{thm:rank}, we need the following lemma on Eulerian triangulations of $\PP$.

\begin{lemma}\label{lem:eulerian}
An Eulerian triangulation $G$ of $\PP$ is $3$-colorable if and only if $G^*$ is not bipartite.
\end{lemma}

\begin{proof}
If $G$ is $3$-colorable, then $G^*$ is not bipartite by Lemma~\ref{lem:nonor}.
Conversely, suppose that $G$ is not $3$-colorable.
Let $p\colon S^2\to\PP$ be the double cover, let $\tilde G=p^{-1}(G)$, and let $\tau$ be the non-trivial deck transformation, which has no fixed points.
The faces of $\tilde G$ are the lifts of the faces of $G$.
A loop would project to a loop.
Two parallel edges oriented from the same initial vertex would project to the same oriented edge, since $G$ is simple.
By uniqueness of path lifting, they would coincide.
Thus $\tilde G$ is a plane triangulation.
It is Eulerian, and hence it has a proper $3$-coloring $\tilde c$~\cite{Heawood1898,TsaiWest2011}.
This coloring is unique up to a permutation of the colors, since the coloring of one face determines the coloring of every adjacent face.
Hence $\tilde c\circ\tau=\pi\circ\tilde c$ for a permutation $\pi$ with $\pi^2=\mathrm{id}$.
If $\pi=\mathrm{id}$, then $\tilde c$ descends to a proper $3$-coloring of $G$, a contradiction.
Therefore, $\pi$ is a transposition.

Color a face of $\tilde G$ according to whether its colors $0,1,2$ appear counterclockwise or clockwise with respect to an orientation of $S^2$.
Two faces that share an edge have the same third color and traverse the common edge in opposite directions, and thus this is a proper $2$-coloring of the faces.
Since $\tau$ reverses the orientation and $\pi$ reverses the cyclic order of the colors, the coloring is $\tau$-invariant and descends to a proper $2$-coloring of the faces of $G$, that is, of the vertices of $G^*$.
\end{proof}

\begin{proof}[Proof of Theorem~\ref{thm:core}]
(a) This is Lemma~\ref{lem:k6}~(b).

(b) This is Lemma~\ref{lem:parity}~(i).

(c) Suppose that $G$ is neither $K_6$ nor $3$-colorable.
If $G$ is Eulerian, then $G^*$ is bipartite by Lemma~\ref{lem:eulerian}, and $d(G)=2-\chi(\PP)=1$ by Theorem~\ref{thm:rank}~(i).
If $G$ has a vertex $v$ of odd degree, then $G^*$ is not bipartite, since the faces at $v$ form a cycle of odd length in $G^*$, and $d(G)=1$ by Theorem~\ref{thm:rank}~(ii).
In both cases, $G$ is q-mixed by Proposition~\ref{prop:affine}~(b).

The last statement follows from (a)--(c), since $K_6$ is not $3$-colorable.
\end{proof}

\section{\texorpdfstring{Proofs of Theorem~\ref{thm:main} and Corollary~\ref{cor:classification}}{Proofs of Theorem 1.4 and Corollary 1.5}}\label{sec:mainproof}

In this section we deduce Theorem~\ref{thm:main} from Theorem~\ref{thm:core}.

\subsection{Separating 3-Cycles and Cores}\label{sec:cores}

Throughout this subsection, $G$ is a triangulation of $\PP$.
For a separating $3$-cycle $C$ of $G$, let $D(C)$ be the closed disk bounded by $C$ (Lemma~\ref{lem:pp-sep}).

\begin{lemma}\label{lem:nested}
For distinct separating $3$-cycles $C$ and $C'$, either one of $D(C)$ and $D(C')$ contains the other, or their interiors are disjoint.
\end{lemma}

\begin{proof}
Let $\Sigma'$ be the closure of $\PP\setminus D(C)$.
No edge of $G$ joins a vertex in the interior of $D(C)$ to a vertex outside $D(C)$, since it would have to cross $C$.
An edge joining two vertices of $C$ is an edge of $C$, as $G$ is simple, and an edge joining a vertex of $C$ to a vertex in the interior (exterior) of $D(C)$ lies in $D(C)$ (in $\Sigma'$).
Hence $C'\subseteq D(C)$ or $C'\subseteq\Sigma'$.
In the first case $C'$ bounds a closed disk in $D(C)$ by the Jordan--Schoenflies theorem, which is $D(C')$ by uniqueness (Lemma~\ref{lem:pp-sep}).
In the second case the interior of $D(C)$ is connected and disjoint from $C'$, and hence it lies in the interior of $D(C')$ or in its complement.
\end{proof}

\begin{definition}\label{def:core}
A separating $3$-cycle is \emph{maximal} if its disk is not contained in the disk of another separating $3$-cycle.
Let $S_1,\dots,S_k$ be the maximal separating $3$-cycles of $G$.
By Lemma~\ref{lem:nested}, their disks have disjoint interiors, and the disk of every separating $3$-cycle is contained in one of them.
The \emph{core} $\core$ is the triangulation of $\PP$ obtained from $G$ by deleting the vertices in the interiors of $D(S_1),\dots,D(S_k)$.
Thus $S_1,\dots,S_k$ are faces of $\core$.
For $i=1,\dots,k$, let $H_i$ be the plane triangulation consisting of the faces of $G$ in $D(S_i)$ together with the face $S_i$.
Finally, let
\[
\cN(G)=\{S_i: H_i \text{ admits a full face at } S_i\}.
\]
\end{definition}

To see that $\core$ and $H_1,\dots,H_k$ are triangulations as claimed, we apply Lemma~\ref{lem:decomp} to $S_1,\dots,S_k$ one after another.
By Lemma~\ref{lem:pp-sep}, each step splits off the plane triangulation $H_i$ and leaves a triangulation of $\PP$ in which the faces in $D(S_i)$ are replaced by the single face $S_i$.
The disks $D(S_1),\dots,D(S_k)$ have disjoint interiors, and hence this step does not change the other disks.
Thus each remaining $S_j$ is still a contractible $3$-cycle that does not bound a face, and it is still separating by Lemma~\ref{lem:pp-sep}.
In particular, $G$ is obtained from $\core$ by pasting $H_i$ into $S_i$ with respect to $S_i$, for $i=1,\dots,k$.

\begin{lemma}\label{lem:core}
The core $\core$ is a triangulation of $\PP$ without separating $3$-cycles.
\end{lemma}

\begin{proof}
Let $C$ be a separating $3$-cycle of $\core$.
Since $G$ is obtained from $\core$ by pasting $H_1,\dots,H_k$ into distinct faces, $C$ is a separating $3$-cycle of $G$ by Lemma~\ref{lem:sep-paste}, applied $k$ times.
Hence $D(C)\subseteq D(S_j)$ for some $j$.
Since the vertices of $C$ lie in $\core$, they lie on $S_j$, and thus $C=S_j$, as $G$ is simple.
But $S_j$ bounds a face of $\core$, which contradicts Lemma~\ref{lem:cuts}~(b).
\end{proof}

\subsection{The Transfer Lemma}\label{sec:transfer}

\begin{figure}[ht]
\centering
\begin{tikzpicture}[scale=1.15, vx/.style={circle,fill=black,inner sep=1.2pt}, th/.style={line width=2.2pt}]
\begin{scope}
\coordinate (x) at (0,0); \coordinate (y) at (2,0); \coordinate (z) at (1,1.73);
\coordinate (a) at (1,-1.0); \coordinate (b) at (2.3,1.5); \coordinate (c) at (-0.3,1.5);
\fill[gray!15] (x)--(y)--(z)--cycle;
\draw (x)--(a)--(y); \draw (y)--(b)--(z); \draw (z)--(c)--(x);
\draw[th] (x)--(y); \draw (y)--(z)--(x);
\draw[th] (b)--(z); \draw[th] (c)--(x);
\node at (1,0.6) {\small $f_j$};
\foreach \p in {x,y,z,a,b,c} \node[vx] at (\p) {};
\node at (1,-1.6) {(a) one edge of $\partial f_j$ in $X$};
\end{scope}
\begin{scope}[xshift=6cm]
\coordinate (x) at (0,0); \coordinate (y) at (2,0); \coordinate (z) at (1,1.73);
\coordinate (a) at (1,-1.0); \coordinate (b) at (2.3,1.5); \coordinate (c) at (-0.3,1.5);
\fill[gray!15] (x)--(y)--(z)--cycle;
\draw (x)--(a)--(y); \draw (y)--(b)--(z); \draw (z)--(c)--(x);
\draw[th] (x)--(y)--(z)--(x);
\node at (1,0.6) {\small $f_j$};
\foreach \p in {x,y,z,a,b,c} \node[vx] at (\p) {};
\node at (1,-1.6) {(b) $f_j$ is a full face of $X$};
\end{scope}
\end{tikzpicture}
\caption{A face $f_j$ of $G_0$ (shaded) into which $T_j$ is pasted, its three neighboring faces, and some edges of $X$ (thick).
In (a) the perfect matching of $G^*$ crosses $\partial f_j$ once, and in (b) three times.
The situation in (b) is possible only if $T_j$ admits a full face at $f'_j$.}
\label{fig:transfer}
\end{figure}
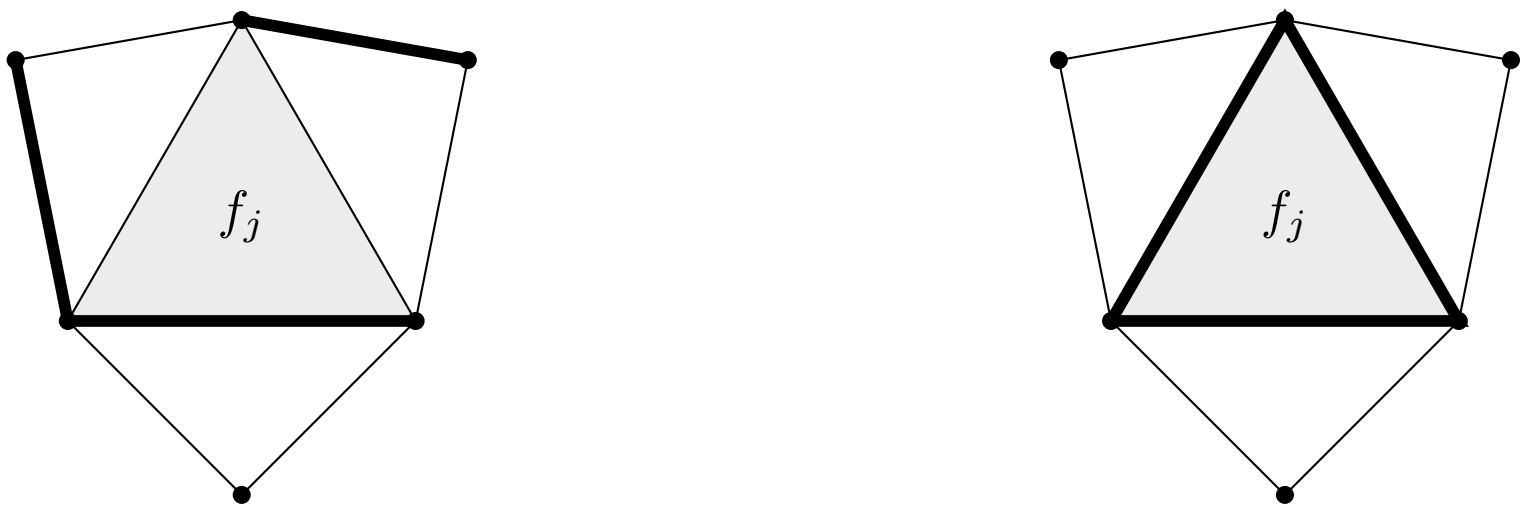

The following transfer lemma is the basic tool for pasted triangulations.
Two typical situations are illustrated in Figure~\ref{fig:transfer}.

\begin{lemma}\label{lem:transfer}
Let $G$ be obtained from a triangulation $G_0$ of $\PP$ by pasting plane triangulations $T_1,\dots,T_m$ into distinct faces $f_1,\dots,f_m$ of $G_0$, where $T_j$ is pasted with respect to its face $f'_j$.
Let $\cN_0=\{f_j: T_j \text{ admits a full face at } f'_j\}$.
\begin{enumerate}[label=\textup{(\alph*)}]
\item If $M$ is a perfect matching of $G^*$, then $X=M\cap E(G_0)$ is a $\{1,3\}$-factor of $G_0^*$ with $Y(X)\subseteq\cN_0$ and $\kappa(X)=\kappa(M)$.
\item Conversely, for every $\{1,3\}$-factor $X$ of $G_0^*$ with $Y(X)\subseteq\cN_0$ there is a perfect matching $M$ of $G^*$ with $M\cap E(G_0)=X$, and then $\kappa(M)=\kappa(X)$.
\end{enumerate}
\end{lemma}

\begin{proof}
We perform the pastings one at a time and apply Lemma~\ref{lem:paste} to each of them.

(a) By Lemma~\ref{lem:paste}~(a), $X$ is a $\{1,3\}$-factor of $G_0^*$, and $M\cap E(T_j)$ is a $\{1,3\}$-factor of $T_j^*$ for every $j$.
A face of $G_0$ other than $f_1,\dots,f_m$ is a face of $G$, and hence it is not a full face of $X$.
Suppose that $f_j\in Y(X)$.
Then $|M\cap\partial f_j|=3$, and $f'_j$ is the only full face of $M\cap E(T_j)$, since the other faces of $T_j$ are faces of $G$.
Hence $T_j$ admits a full face at $f'_j$ by Lemma~\ref{lem:colorings}, that is, $f_j\in\cN_0$.
Finally, $C_{M\cap E(T_j)}\in\cB(T_j^*)$ for every $j$ by Lemma~\ref{lem:dim}~(b), since $T_j$ is a plane triangulation.
Hence $C_M\in\cB(G^*)$ if and only if $C_X\in\cB(G_0^*)$ by Lemma~\ref{lem:paste}~(b), that is, $\kappa(M)=\kappa(X)$.

(b) For every $j$ we choose a $\{1,3\}$-factor $P_j$ of $T_j^*$ with $P_j\cap\partial f'_j=X\cap\partial f_j$ and $Y(P_j)\subseteq\{f'_j\}$.
If $|X\cap\partial f_j|=1$, say $X\cap\partial f_j=\{e_j\}$, let $P_j$ be a perfect matching of $T_j^*$ containing $e_j$, which exists by B\"abler's theorem.
If $f_j\in Y(X)$, then $f_j\in\cN_0$, and we let $P_j=X_\varphi$ for a $2$-coloring $\varphi$ of $T_j$ in which $f'_j$ is the only monochromatic face.
By Lemma~\ref{lem:paste}~(c), $M=X\cup P_1\cup\dots\cup P_m$ is a $\{1,3\}$-factor of $G^*$.
A full face of $M$ would be a face of $G_0$ in $Y(X)\setminus\{f_1,\dots,f_m\}$ or a face of some $T_j$ in $Y(P_j)\setminus\{f'_j\}$, and both sets are empty.
Hence $M$ is a perfect matching of $G^*$ with $M\cap E(G_0)=X$, and $\kappa(M)=\kappa(X)$ by (a).
\end{proof}

\subsection{Completion of the Proofs}\label{sec:mainproof-completion}

\begin{lemma}\label{lem:fullface}
Let $G$ be a $3$-colorable triangulation of $\PP$ without separating $3$-cycles, and let $f$ be a face of $G$.
Then $G^*$ has a $\{1,3\}$-factor $X$ with $Y(X)=\{f\}$, and $\kappa(X)=1$.
\end{lemma}

\begin{proof}
By Lemmas~\ref{lem:cuts}~(c), \ref{lem:nonor}, and~\ref{lem:bicritical}, $G^*$ is bicritical.
Let $g_1,g_2,g_3$ be the faces that share the edges $e_1,e_2,e_3$ with $f$.
They are distinct, since two faces share at most one edge.
Hence $G^*-g_1-g_2$ has a perfect matching $P$, and $P$ contains the edge $e_3$, since $f$ has no other neighbor in $G^*-g_1-g_2$.
The set $X=\{e_1,e_2\}\cup P$ is a $\{1,3\}$-factor whose only full face is $f$: the faces $g_1,g_2,g_3$ contain exactly one edge of $X$, namely $e_1$, $e_2$, and $e_3$, and every other face contains exactly one edge of $P$ and no edge of $f$.
By Lemma~\ref{lem:parity}, $\kappa(X)=1$.
\end{proof}

\begin{proof}[Proof of Theorem~\ref{thm:main}]
By Lemma~\ref{lem:core}, $\core$ is a triangulation of $\PP$ without separating $3$-cycles, and $G$ is obtained from $\core$ by pasting the triangulations $H_i$ into the faces $S_i$.

(iv)$\Rightarrow$(i): By Lemma~\ref{lem:transfer}~(a) with $G_0=\core$ and $\cN_0=\cN(G)=\emptyset$, every perfect matching $M$ of $G^*$ restricts to a perfect matching $X$ of $(\core)^*$, and $\kappa(M)=\kappa(X)=0$ by Lemma~\ref{lem:parity}.
Hence every spanning quadrangulation of $G$ is bipartite by Lemma~\ref{lem:bip}.

(i)$\Rightarrow$(iv): We show that $G$ has a spanning non-bipartite quadrangulation if (iv) fails.
If $\core$ is not $3$-colorable, then by Theorem~\ref{thm:core} and Lemma~\ref{lem:bip} there is a perfect matching $X$ of $(\core)^*$ with $\kappa(X)=1$, and Lemma~\ref{lem:transfer}~(b) lifts $X$ to a perfect matching $M$ of $G^*$ with $\kappa(M)=1$.
If $\core$ is $3$-colorable and some $H_i$ admits a full face at $S_i$, then $S_i\in\cN(G)$, and Lemma~\ref{lem:fullface} gives a $\{1,3\}$-factor $X$ of $(\core)^*$ with $Y(X)=\{S_i\}$ and $\kappa(X)=1$.
Again, Lemma~\ref{lem:transfer}~(b) lifts $X$ to a perfect matching $M$ of $G^*$ with $\kappa(M)=1$.
In both cases $G-M$ is a spanning non-bipartite quadrangulation by Lemma~\ref{lem:bip}.

(iv)$\Rightarrow$(iii): By Lemma~\ref{lem:qe}, a plane triangulation $H_i$ that does not admit a full face at $S_i$ is quasi-Eulerian with respect to $S_i$.

(iii)$\Rightarrow$(ii): $G$ is obtained from the $3$-colorable triangulation $\core$ by pasting the triangulations $H_i$, which are quasi-Eulerian with respect to $S_i$.

(ii)$\Rightarrow$(i): Let $G$ be obtained from a $3$-colorable triangulation $G_0$ of $\PP$ by pasting triangulations $T_j$ that are quasi-Eulerian with respect to the pasted faces $f'_j$.
By Lemma~\ref{lem:qe-easy}, no $T_j$ admits a full face at $f'_j$, and thus $\cN_0=\emptyset$ in Lemma~\ref{lem:transfer}.
Hence every perfect matching $M$ of $G^*$ restricts to a perfect matching $X$ of $G_0^*$, and $\kappa(M)=\kappa(X)=0$ by Lemma~\ref{lem:parity}.
\end{proof}

\begin{proof}[Proof of Corollary~\ref{cor:classification}]
Since $G$ has spanning quadrangulations, exactly one of the three cases occurs.
By Theorem~\ref{thm:main}, $G$ is q-even if and only if $G$ is obtained as in Theorem~\ref{thm:main}~(ii), and by Theorem~\ref{thm:noguchi}, $G$ is q-odd if and only if $G$ is obtained as in Theorem~\ref{thm:noguchi}.
\end{proof}

Condition (iv) of Theorem~\ref{thm:main} can be checked in polynomial time.
The separating $3$-cycles, and hence $\core$ and the triangulations $H_i$, are found by examining all $3$-cycles of $G$.
A proper $3$-coloring of a triangulation is determined by the colors of the vertices of one face, and thus it is easy to decide whether $\core$ is $3$-colorable.
By Lemma~\ref{lem:colorings}, $H_i$ admits a full face at $S_i$ if and only if $H_i^*$ has a $\{1,3\}$-factor whose only full face is $S_i$.
This holds if and only if the graph obtained from $H_i^*$ by deleting the vertex $S_i$ and its three neighbors has a perfect matching.

\subsection{When One Pasting Suffices}\label{sec:one-pasting}

We now determine which individual pastings suffice to change the set of types in Lemma~\ref{lem:transfer}.

\begin{proposition}\label{prop:one-face}
Let $G$ be a triangulation of $\PP$ such that all perfect matchings of $G^*$ have the same type $b$.
Let $\mathcal R(G)$ consist of the faces $f$ for which some $\{1,3\}$-factor $X$ of $G^*$ has type $1-b$ and $Y(X)=\{f\}$.

Paste plane triangulations into distinct faces of $G$ to obtain $G'$.
Let $U$ consist of the faces of $G$ at which the pasted piece admits a full face at its pasted face.
Then $G'$ is q-mixed if and only if $U\cap\mathcal R(G)\ne\emptyset$.
In that case, any one of the prescribed pastings at a face in this intersection suffices to make $G$ q-mixed.

Writing $V(\mathcal R(G))$ for the set of vertices incident with faces in $\mathcal R(G)$, we have
\[
 |\mathcal R(G)|=|V(\mathcal R(G))|+|V(\core)|-2\ge 2|V(\core)|-2.
\]
\end{proposition}

\begin{proof}
Let $T$ be a plane triangulation that is quasi-Eulerian with respect to a face $r$.
Fix a construction of $T$ as in Definition~\ref{def:qe}, starting with an Eulerian plane triangulation $W$ without separating $3$-cycles, with $r$ red.
We define a set $L(T,r)$ of faces of $T$ recursively with respect to this construction.
To form $L(T,r)$, start with the blue faces of $W$ and replace each blue face $s$ receiving a piece $T_s$ by $L(T_s,s')$, where $s'$ is the pasted face of $T_s$.

We show by induction on $|V(T)|$ that every $\{1,3\}$-factor of $T^*$ with $r$ full has a full face in $L(T,r)$, and that for each $u\in L(T,r)$ some such factor has precisely $r$ and $u$ full.
Indeed, on restricting to $W$ by Lemma~\ref{lem:paste}~(a), some blue face $s$ is full by Lemma~\ref{lem:parity-plane}.
Either $s$ survives or $s'$ is full in the restriction to $T_s$, where induction applies.

Conversely, let $s$ be the blue face giving rise to $u$.
By Noguchi~\cite[Lemma~22~(ii)]{Noguchi2024}, $W$ has a vertex $2$-coloring in which only $r$ and $s$ are monochromatic.
By Lemma~\ref{lem:colorings} this gives a factor of $W^*$ with exactly $r$ and $s$ full.
If $s$ was replaced, use induction to make just $s'$ and $u$ full in $T_s$.
In each other piece use a perfect matching of its dual containing the prescribed boundary edge, as in Lemma~\ref{lem:paste}~(d).
Lemma~\ref{lem:paste}~(c) gives the desired factor, including the base case in which no blue face was replaced.
This completes the induction.
It follows that $L(T,r)$ consists of the faces $u\ne r$ for which some $\{1,3\}$-factor of $T^*$ has precisely $r$ and $u$ full.
In particular, $L(T,r)$ does not depend on the chosen construction.

Put $H=\core$.
Every perfect matching of $H^*$ has type $b$ by Lemma~\ref{lem:transfer}~(b).
For each face $r$ of $H$ there is a factor of type $1-b$ with only $r$ full.
Indeed, if $b=0$, then $H$ is $3$-colorable by Theorem~\ref{thm:core}, and thus Lemma~\ref{lem:fullface} applies.
If $b=1$, then $H=K_6$ by Theorem~\ref{thm:core}.
Assign the color $0$ to the vertices of $r$ and the color $1$ to the other three vertices.
The nine bichromatic edges each lie on two faces, and each non-monochromatic face contains two such edges.
Thus nine of the ten faces are non-monochromatic, and Lemma~\ref{lem:colorings} gives the assertion.

Every piece pasted into $H$ to form $G$ is quasi-Eulerian with respect to its pasted face.
Otherwise Lemmas~\ref{lem:qe} and~\ref{lem:transfer}~(b) would extend one of the preceding factors to a perfect matching of $G^*$ of type $1-b$.
In $F(H)$ replace each face $r$ receiving a piece $T_r$ by $L(T_r,r')$, where $r'$ is its pasted face.
Denote the resulting family by $R$.

Restriction to $H$ preserves type by Lemma~\ref{lem:dim} and Lemma~\ref{lem:paste}~(a) and~(b), since the complement on each plane piece is a cut.
Thus a factor $X$ of $G^*$ of type $1-b$ restricts to a factor with a full face $r$.
Either $r$ survives or $X$ has a full face in $L(T_r,r')$.
Hence $Y(X)\cap R\ne\emptyset$.
If $Y(X)=\{f\}$, this gives $f\in R$, and thus $\mathcal R(G)\subseteq R$.

Conversely, for $u\in R$ take a factor of $H^*$ of type $1-b$ with only the corresponding face $r$ full.
If $r$ was replaced, use the factor with only $r'$ and $u$ full in $T_r$.
Extend over the other pieces as above.
The resulting factor retains type $1-b$ and only $u$ is full.
Thus $R=\mathcal R(G)$.

By Lemma~\ref{lem:transfer}, type $b$ persists in $G'$, and type $1-b$ occurs there precisely when some factor $X$ of $G^*$ of type $1-b$ satisfies $Y(X)\subseteq U$.
By the preceding two paragraphs this is equivalent to $U\cap R\ne\emptyset$.
At any face in this intersection the prescribed pasting alone therefore suffices.

Initially the $2h-2$ faces of $H$ cover all $h=|V(H)|$ vertices.
Replacing a face by the $n-2$ blue faces of an $n$-vertex Eulerian plane triangulation increases both counts by $n-3$, since every vertex, including each boundary vertex, is incident with a blue face.
Pieces pasted into red faces contribute no new covered vertices.
The difference remains $h-2$ throughout the recursion, and all vertices of $H$ remain covered.
\end{proof}

Since $K_4$ admits a full face at every face, $\mathcal R(G)$ is precisely the set of faces at which pasting $K_4$ makes $G$ q-mixed.

\subsection{The Rank after Pasting Plane Triangulations}\label{sec:plane-rank}

In Remark~\ref{rem:rank-sharp}, pasting an octahedron into a face of $K_6$ leaves the rank unchanged.
To determine which plane triangulations increase the rank, we extend Lemma~\ref{lem:transfer} to arbitrary closed surfaces, keeping track of the coset of each complement.

For a triangulation $T$, write $[C]_T$ for the class of $C\in\cZ(T^*)$ in $\mathcal{H}(T)=\cZ(T^*)/\cB(T^*)$ and put
\[
 \mathcal C(T)=\{[C_M]_T:M\text{ is a perfect matching of }T^*\}.
\]

\begin{proposition}\label{prop:plane-rank}
Let $G$ be obtained by pasting plane triangulations into distinct faces of a triangulation $H$ of a closed surface $S$.
Let $U$ consist of the faces of $H$ at which the pasted triangulation is not quasi-Eulerian with respect to its pasted face.
Restriction to $E(H)$ induces an isomorphism $\rho\colon\mathcal{H}(G)\to\mathcal{H}(H)$ such that
\[
 \rho(\mathcal C(G))=
 \{[C_X]_H:X\text{ is a }\{1,3\}\text{-factor of }H^*,\ Y(X)\subseteq U\}.
\]
If $H$ has no separating $3$-cycle, then
\[
 d(G)=\begin{cases}
 d(H)&\text{if }U=\emptyset,\\
 2-\chi(S)&\text{otherwise}.
 \end{cases}
\]
\end{proposition}

\begin{proof}
Consider first a single pasting.
Sum the face parity equations for a vector in $\cZ(G^*)$ over the surviving faces of the plane piece.
Each internal edge is counted twice, and hence the vector meets the common triangle in an even number of edges.
Thus the two restrictions belong to the respective dual cycle spaces.
A cut restricts to a cut on each side.
Now suppose that the restriction to $H$ is a cut.
The restriction to the plane piece is always a cut, since it belongs to the dual cycle space of a plane triangulation (Lemma~\ref{lem:dim}~(b)).
The two vertex labelings defining these cuts agree on the common triangle after possibly reversing one labeling.
Hence the original vector is a cut.
This proves injectivity, and both quotient spaces have dimension $2-\chi(S)$.
Repeating the argument gives $\rho$.

By Lemma~\ref{lem:paste}~(a), a perfect matching of $G^*$ restricts to a factor $X$ of $H^*$ with full faces only at pastings.
If $f\in Y(X)$, all three edges of $\partial f$ are used, and thus the restriction to the corresponding plane piece has its pasted face as its only full face.
By Lemmas~\ref{lem:colorings} and~\ref{lem:qe}, the dual of the plane piece admits such a factor if and only if $f\in U$.
Thus $Y(X)\subseteq U$.

Conversely, given a $\{1,3\}$-factor $X$ of $H^*$ with $Y(X)\subseteq U$, use such a factor at each full face of $X$.
At every other pasting choose a perfect matching of the dual of the plane piece containing the prescribed edge, by B\"abler's theorem.
These choices agree on common edges, and hence Lemma~\ref{lem:paste}~(c) gives a perfect matching of $G^*$.
Restriction commutes with complementation, proving the equality.

Thus $\mathcal C(H)\subseteq\rho(\mathcal C(G))$, with equality if $U=\emptyset$.
By Proposition~\ref{prop:affine}, $d(G)\ge d(H)$, with equality if $U=\emptyset$ or if $d(H)=2-\chi(S)$.
Suppose now that $H$ has no separating $3$-cycle, $d(H)<2-\chi(S)$, and $U\ne\emptyset$.
Fix $f\in U$.
We construct a $\{1,3\}$-factor $X$ of $H^*$ with $Y(X)=\{f\}$ and $[C_X]_H$ outside the affine hull of $\mathcal C(H)$.

If $H=K_6$, color the vertices of $f$ one color and the others another.
As in the proof of Proposition~\ref{prop:one-face}, the monochromatic edges give a factor $X$ with $Y(X)=\{f\}$ and $[C_X]_H=0$, whereas $\mathcal C(H)$ consists of the unique nonzero class by Lemma~\ref{lem:k6}~(b).

Suppose now that $H\ne K_6$.
Since $d(H)<2-\chi(S)$, $H^*$ is not bipartite by Theorem~\ref{thm:rank}~(i), and thus $H$ is Eulerian and $d(H)=1-\chi(S)$ by Theorem~\ref{thm:rank}~(ii).
Delete two neighbors of $f$ in $H^*$ and take a perfect matching of the remainder by Lemmas~\ref{lem:cuts}~(c) and~\ref{lem:bicritical}.
Add the two edges from $f$ to the deleted neighbors to obtain $X$.
Then $Y(X)=\{f\}$, since $f$ is matched to its third neighbor and every other vertex now has degree one in $X$.
Every cut of $H$ has even size, and thus parity is well defined on $\mathcal{H}(H)$.
Counting degrees in $C_X$ gives $|C_X|=|F(H)|-|Y(X)|$.
Since $|F(H)|$ is even, $[C_X]_H$ is odd, whereas the entire affine hull of $\mathcal C(H)$ is even.

In either case the affine hull of $\mathcal C(H)$ has codimension one.
Since $Y(X)\subseteq U$, the new class belongs to $\rho(\mathcal C(G))$, giving $d(G)=2-\chi(S)$.
\end{proof}

\section{\texorpdfstring{Proofs of Corollaries~\ref{cor:orientable} and~\ref{cor:nonorientable}}{Proofs of Corollaries 1.7 and 1.8}}\label{sec:surfaces}

\begin{proof}[Proof of Corollary~\ref{cor:orientable}]
Let $G$ be a triangulation of $S$.
If $S$ is the sphere, every spanning quadrangulation is bipartite by Lemma~\ref{lem:bip}.
Otherwise $S$ has positive genus, and hence $d(G)\ge1$ by Proposition~\ref{prop:genus}.
The assertion follows from Proposition~\ref{prop:affine}~(a).
\end{proof}

For the second part of Corollary~\ref{cor:nonorientable}, we use the following lemma.

\begin{lemma}\label{lem:samecolor}
Let $W$ be an Eulerian plane triangulation whose faces are properly colored red and blue, and let $f_1,\dots,f_m$ be distinct red faces of $W$.
For each $j=1,\dots,m$, let $G_j$ be a triangulation of a closed surface.
Let $G$ be obtained from $W$ by pasting each $f_j$ and a face of $G_j$.
Then $G$ is q-even if and only if every $G_j$ is q-even.
\end{lemma}

\begin{proof}
Suppose first that every $G_j$ is q-even.
Let $M$ be a perfect matching of $G^*$.
By Lemma~\ref{lem:paste}~(a), applied repeatedly, $X=M\cap E(W)$ is a $\{1,3\}$-factor of $W^*$, and $Y(X)\subseteq\{f_1,\dots,f_m\}$, since the other faces of $W$ are faces of $G$.
All faces in $Y(X)$ are red, and thus $Y(X)=\emptyset$ by Lemma~\ref{lem:parity-plane}.
Hence $|M\cap\partial f_j|=1$ for every $j$, and $M_j=M\cap E(G_j)$ is a perfect matching of $G_j^*$ by Lemma~\ref{lem:paste}~(a).
As $G_j$ is q-even, $C_{M_j}\in\cB(G_j^*)$ by Lemma~\ref{lem:bip}, and $C_X\in\cB(W^*)$ by Lemma~\ref{lem:dim}~(b).
By Lemma~\ref{lem:paste}~(b), applied repeatedly, $C_M\in\cB(G^*)$, and therefore $G-M$ is bipartite by Lemma~\ref{lem:bip}.

Conversely, if some $G_j$ has a spanning non-bipartite quadrangulation, first paste $f_j$ and the chosen face of $G_j$.
By Lemma~\ref{lem:paste}~(d), such a quadrangulation exists after this and each subsequent pasting.
\end{proof}

\begin{proof}[Proof of Corollary~\ref{cor:nonorientable}]
If $\fw(G)\ge4$, then $G$ has no non-contractible $3$-cycle, since $\fw(G)$ equals the length of a shortest non-contractible cycle~\cite{Mohar1997}.
Therefore, it suffices to prove the first statement under the assumption that every separating $3$-cycle of $G$ is contractible, and we use induction on $|V(G)|$.
If $G$ has no separating $3$-cycle, then $G$ is not $K_6$ by Lemma~\ref{lem:k6}~(b), and Theorem~\ref{thm:rank} gives $d(G)\ge1-\chi(N_k)=k-1\ge1$.
Hence $G$ has a spanning non-bipartite quadrangulation by Proposition~\ref{prop:affine}~(a).

Otherwise, let $C$ be a separating $3$-cycle of $G$.
Since $C$ is contractible, it bounds a closed disk $\Omega$ in $N_k$~\cite{Epstein1966}.
The interior of $\Omega$ contains a vertex of $G$, since otherwise $C$ would bound a face, contradicting Lemma~\ref{lem:cuts}~(b).
Moreover, $N_k\setminus\Omega$ contains a vertex of $G$, since otherwise $N_k$ would be the union of $\Omega$ and a single face bounded by $C$.
Let $G'$ be obtained from $G$ by deleting the vertices in the interior of $\Omega$.
Then $G'$ is a triangulation of $N_k$ in which the interior of $\Omega$ is a face, it has fewer vertices than $G$, and $G$ is obtained by pasting the plane triangulation formed by the faces of $G$ in $\Omega$ and an additional face bounded by $C$ into this face of $G'$.
By Lemma~\ref{lem:sep-paste}, every separating $3$-cycle of $G'$ is a separating $3$-cycle of $G$, and hence it is contractible.
By induction, $G'$ has a spanning non-bipartite quadrangulation, and by Lemma~\ref{lem:paste}~(d), $G$ has one as well.

For the second statement, let $k\ge2$, let $m\ge2$ with $2m\ge k$, and let $W$ be the double pyramid over a cycle of length $2m$, that is, the plane triangulation obtained from the cycle by adding two vertices adjacent to all its vertices.
It is Eulerian, and it has $2m$ red and $2m$ blue faces.
Let $J$ be a $3$-colorable triangulation of $\PP$.
For instance, the barycentric subdivision of a triangulation of $\PP$ is $3$-colorable, by coloring each vertex with the dimension of the simplex that it represents.
By Lemma~\ref{lem:parity}, $J$ is q-even.
Let $G$ be obtained from $W$ by pasting $k$ distinct red faces of $W$ and faces of $k$ copies of $J$.
Then $G$ is a triangulation of $S^2\#\PP\#\dots\#\PP=N_k$, and $G$ is q-even by Lemma~\ref{lem:samecolor}.
By the first statement, $G$ has a non-contractible separating $3$-cycle, and hence $\fw(G)\le3$.
For instance, the boundary of each pasted face is a separating $3$-cycle by Lemma~\ref{lem:sep-paste}, and it is not contractible, since it separates $N_k$ into an open M\"obius band and $N_{k-1}$ minus a closed disk, neither of which is an open disk~\cite{Epstein1966}.
As $\fw(G)\ge3$, we obtain $\fw(G)=3$.
\end{proof}

\section*{Acknowledgments}

Kenta Noguchi was supported by JSPS KAKENHI Grant Number JP26K06898.
Yoshio Sano was supported by JSPS KAKENHI Grant Number JP23K03194 and MEXT Supporting Pioneering Research through AI for 1,000 Discovery challenges Program (SPReAD) Japan Grant Number JPMXP1726292712.

\end{document}